\documentclass[12pt,a4paper]{article}
\usepackage[OT1]{fontenc}
\usepackage[utf8]{inputenc}
\usepackage[english]{babel}
\usepackage{amsmath,amssymb,amsthm}
\usepackage[margin=25mm]{geometry}
\usepackage[hidelinks]{hyperref}
\hypersetup{pdftitle={Cyclic Noncommutative Two-Valued Groups and Non-Backtracking Walks on Graphene and Fullerenes},pdfauthor={V. M. Buchstaber}}
\newtheorem{theorem}{Theorem}[section]
\newtheorem{proposition}[theorem]{Proposition}
\newtheorem{lemma}[theorem]{Lemma}
\newtheorem{corollary}[theorem]{Corollary}
\theoremstyle{definition}

\theoremstyle{remark}
\newtheorem*{remark}{Remark}
\newcommand{\Z}{\mathbb Z}
\newcommand{\HH}{\mathbb H}
\newcommand{\E}{\mathbb E}
\newcommand{\PP}{\mathbb P}
\newcommand{\mult}{\operatorname{mult}}
\newcommand{\tr}{\operatorname{tr}}
\newcommand{\PSL}{\operatorname{PSL}}
\newcommand{\FF}{\mathcal F}
\newcommand{\TT}{\mathcal T}
\newcommand{\BB}{\mathcal B}
\title{Cyclic Noncommutative Two-Valued Groups\\ and Non-Backtracking Walks on Graphene and Fullerenes}
\author{V. M. Buchstaber}
\date{}
\begin{document}
\maketitle
\begin{abstract}
This paper is devoted to applications of two-valued groups to
non-backtracking random walks and problems on graphene,
nanotubes and fullerenes. Conway's topograph relates the commutative
two-valued group of lax vectors studied by Buchstaber and Veselov
to a noncommutative two-valued group of modular transformations
acting in pairs on the directed edges of the Conway tree. We show
that the projective correspondence defined by Chekhov's turn matrices
and the normalized Hashimoto operator realize the same marked element
of the noncommutative two-valued group introduced in this paper.
We define the \emph{normalized character of a fullerene} using
its directed-edge representation and show that this character
determines both the mean return probabilities of the non-backtracking
random walk and the length distribution of the fullerene's primitive
zigzags. We introduce a universal four-valent transition
graph and show how it relates both to the Conway tree and to
Kekul\'e structures on fullerenes.
We establish a one-to-one correspondence between
the Kekul\'e structures (perfect matchings) of a fullerene and the
eigenfunctions of its normalized Hashimoto operator with eigenvalue
\(-1/2\) taking values in \(\{-1,2\}\). We express
the Fries number in terms of sums of these eigenfunctions around
hexagonal faces.

Liu, Xiang and Zou proved the conjecture of Bille, Buchstaber,
Coste, Kuriki and Spodarev that uniform random fullerenes converge
locally weakly to graphene. We give a new proof of this conjecture
and obtain a quantitative bound on the number of vertices of a
uniformly chosen random fullerene whose neighbourhoods differ
from those of graphene. For each fixed \(r\geq2\), with
probability \(1-O_r(N^{-9})\), at most \(60\pi(10r+11)^2\) of
the \(N\) vertices have a radius-\(r\) ball different from that
of the hexagonal lattice (graphene). Far from the pentagons,
each such ball determines a unique cylindrical model. Both
parameters of an infinite nanotube can be recovered from either
rooted ball sizes or averaged return probabilities.

Under any coupling, the normalized characters converge almost
surely to the graphene trace, uniformly on the unit ball of a
group algebra weighted quadratically by word length. Every fixed
element in the kernel of the quotient map from the fullerene
group algebra to the graphene group algebra acts by operators
of uniformly bounded rank on all fullerenes. Almost surely,
this kernel consists precisely of the finite sums whose
normalized ranks tend to zero along the random sequence.
\end{abstract}

{\raggedright\noindent\textbf{Keywords.} Two-valued groups,
non-backtracking walks, fullerenes, graphene, nanotubes,
local weak convergence, normalized characters, Hashimoto operator,
Ihara zeta function, zigzags.\par}


\section{Introduction}

How much of a fullerene can one recover from the successive
left and right turns of a walk? A walk that always turns the
same way traces a face. Alternating the turns produces a zigzag.
Choosing the turns independently with equal probabilities gives
the non-backtracking random walk. We study all three processes
in a common algebra and ask how their behaviour changes as the
number of vertices increases.

A fullerene \(F\) is the graph of a simple convex three-dimensional
polytope with pentagonal and hexagonal faces. If \(F\) has \(N\)
vertices, it has twelve pentagons and \(N/2-10\) hexagons.
The number of pentagons stays fixed, but their arrangement can
affect the walk far from any pentagon. For example, two caps
with six pentagons each can enclose an arbitrarily long cylinder
of hexagons. A short walk around the cylinder can return to its
initial directed edge even when the same sequence of turns on
the planar hexagonal lattice \(\HH\) (graphene) does not.

This example links two questions. How often does the neighbourhood
of a vertex differ from graphene? Which relations among the turn
operators on graphene hold, exactly or asymptotically, on a
fullerene? We answer the first by combining the geometry of flat
surfaces with the enumeration of fullerene patches. For the second,
we use the same local geometry to control traces and ranks of
operators in representations of two-valued groups.

\medskip
\noindent\textit{From turn words to spectra and zigzags.}
The cyclic order at each vertex defines right and left turn
permutations \(R,L\) on the set \(D(F)\) of directed edges.
Since repeated turns follow a face, \(R^{30}=L^{30}=1\)
on fullerenes and \(R^6=L^6=1\) on graphene. The corresponding
actions of the modular group factor through the triangle groups
\(\Delta(2,3,30)\) and \(\Delta(2,3,6)\), respectively.
Passing to orbits under the automorphism interchanging the
turns gives surjective homomorphisms of marked two-valued groups
\[
 (Y,a)\longrightarrow (Y_{30},a_{30})\longrightarrow (X,A).
\]
Here \(Y\) comes from the modular group, \(Y_{30}\) acts on
every fullerene, and \(X\) acts faithfully on graphene.
The last two groups are cyclic and noncommutative.

The common geometric model is the Conway topographic tree,
or Farey tree \cite{BV-19}. The modular group acts regularly
on its directed edges. The classical description of connected
trivalent ribbon graphs as quotients of this tree
\cite[p.~450]{UZD-17} gives a common model for the two turns.
In Proposition~\ref{conway-cover} we use this description to
realize the directed-edge representations of \(\mathbb C[Y]\)
for graphene, nanotubes and fullerenes as restrictions of a
single faithful representation on the tree. We introduce a universal
four-valent transition graph whose vertices are the directed edges
of the Conway tree. The two possible non-backtracking turns determine
its arrows. The transition graphs of graphene, nanotubes and
fullerenes are obtained as quotients of this universal graph. In Section~\ref{turn-reps} we relate its states
on the tree to the primitive lax vectors of Buchstaber and Veselov
\cite{BV-19} by an equivariant surjection. We also construct a
common commutative quotient of the two groups. In
Section~\ref{kekule} we use the transition graph to characterize
perfect matchings of cubic graphs, including the Kekul\'e
structures of fullerenes.

In his work on graph \(L\)-functions and scattering
\cite{Ch-95a,Ch-95b,Ch-99}, Chekhov related graph spectra to
geodesic functions. Building on the work of Hashimoto and Bass
\cite{H-89,H-90,Bass-92}, he constructed a directed-edge
operator with matrix weights for trivalent ribbon graphs
\cite[\S6]{Ch-99}. We use the representation theory of
two-valued groups \cite{BV-96,B-06} to identify a common
algebraic origin for the projective turn correspondence and
the normalized unweighted operator. Specializing a common
complex shear parameter in Chekhov's matrices
\cite{Ch-99,CF-99,CM-12,C-20} gives faithful algebraic
representations of \(Y,Y_{30},Y_6\) on the projective line
(Theorem~\ref{complex-specializations}).

For fullerenes the algebra \(\mathbb C[Y_{30}]\) is the
subalgebra of the triangle group algebra fixed by the
interchange of turns. It is independent of the fullerene and
its orientation. On functions on \(D(F)\), the marked basis
element \(\mathbf e_{a_{30}}\) acts as \((R+L)/2\), half the
Hashimoto operator \cite{H-89}. In this paper we use the term
\emph{normalized character of a fullerene} \(F\) for the normalized
character \(\chi_F\) of its directed-edge representation
\(\widehat\rho_F\) of \(\mathbb C[Y_{30}]\). Explicitly, for
\(N=|V(F)|\) we put
\(\chi_F(B)=(3N)^{-1}\tr\widehat\rho_F(B)\), since \(F\) has
\(3N\) directed edges. Evaluating \(\chi_F\) on the powers of
\(\mathbf e_{a_{30}}\) gives the mean directed-edge return
probabilities. The Ihara zeta function then relates these
probabilities to the adjacency spectrum. For graphene this
relation recovers all adjacency moments from the multiplicities
of the identity in the two-valued powers of \(A\)
(Section~5.1).

Evaluating the same character on orbits of alternating words
gives the lengths and multiplicities of primitive zigzags by
M\"obius inversion (Theorem~\ref{zigzag-character}). For the
geometry of zigzags see \cite{DFS-03,DDF-04,DD-05,DDS-13}.
Local information may require additional data. For example,
the mean return probability after five steps is \(5/(4N)\)
for every fullerene of order \(N\), whereas the return count
at a specified directed edge equals the number of pentagons
incident with that edge. Section~\ref{pentagon-arrangement}
uses the directed-edge basis, the boundary vectors of individual
pentagons and the ordinary turn and reversal permutations to
study pentagon adjacency and separation \cite{SWA-15,GM-15}.

\medskip
\noindent\textit{From local geometry to random fullerenes.}
Choose \(F_N\) uniformly from the unlabelled fullerenes
\(\FF_N\) of order \(N\) and then choose a uniform vertex \(o_N\).
Write \(B_G(v,r)\) for the rooted induced ball and \(Z_r(F)\)
for the number of vertices of \(F\) whose radius-\(r\) balls
differ from \(B_{\HH}(o,r)\). Bille, Buchstaber, Coste, Kuriki
and Spodarev \cite[Conjecture 1]{BBCKS-25} conjectured local
weak convergence to graphene. Liu, Xiang and Zou
\cite[Theorem 1.1]{LXZ-26} proved the conjecture and established
the sharp order, for each fixed \(r\geq2\),
\[
 \PP\bigl(B_{F_N}(o_N,r)\not\cong B_{\HH}(o,r)\bigr)
 =\frac{\E Z_r(F_N)}N=\Theta_r(N^{-1}).
\]
Their Corollary~1.2 also gives an \(O(N^{-1})\) bound on the
expected absolute error of each fixed adjacency spectral moment.

We bound \(Z_r(F_N)\) itself. For every fixed \(r\geq2\), as
\(N\) tends to infinity through the feasible orders,
\begin{equation*}
 \PP\bigl(Z_r(F_N)>60\pi(10r+11)^2\bigr)=O_r(N^{-9}).
\end{equation*}
Thus, under any coupling, almost surely for each fixed radius
the displayed vertex bound holds for all sufficiently large
orders. The two probabilities answer different questions. A
uniform root can lie on a pentagon even in a typical fullerene.
The second estimate controls the chance of selecting a graph
with more than the stated number of exceptional vertices.

The key is to recognize a cylinder from a finite neighbourhood.
On an infinite \((p,q)\)-nanotube, with \(p\geq q\geq0\),
the first discrepancy in ball sizes occurs at radius \(p+q\),
where the ball has \(q+1\) fewer vertices than its planar
counterpart. The time and size of the first discrepancy in
the return probability averaged over the three initial directions
also determine \(p,q\) (Section~5.2). On a fullerene, developing
a flat disk in the tangent plane shows that every exceptional
radius-\(r\) ball centred more than \(10(r+1)\) edges from the
pentagons is cylindrical and determines its parameters
(Proposition~\ref{flat-limit}).

As in \cite[Lemmas 3.3 and 3.4]{LXZ-26}, a short cycle separating
the pentagons into two sets of six is decisive. By Euler's
formula this is precisely a simple cycle with equally many
left and right turns. Write \(b(F)\) for the minimum length of
such a balanced cycle. The geometric argument gives
\(b(F)\leq2r\) whenever the exceptional cylindrical ball above
occurs. Using the characteristic patches of Buchstaber and
Erokhovets \cite{BE-17}, we show that only \(O_r(1)\) fullerenes
of each order satisfy this inequality. For large orders they
are exactly the capped nanotubes with \(p+q\leq r\)
(Theorem~\ref{char}). This improves the \(O_r(N)\) count for
a fixed finite set of tube types in \cite[Lemma 3.8]{LXZ-26}.
The enumeration bound \(|\FF_N|\geq cN^9\) then gives the
exceptional probability above and a new proof of local weak
convergence (Section~\ref{local-proof}).

The lower bound \(b(F)\geq10\) increases to eighteen under the
isolated pentagon rule. Accordingly the vertex bound holds
without exceptions for \(2\leq r\leq4\), and up to \(r=8\)
for fullerenes with isolated pentagons. In each class a single
character value detects equality in the corresponding lower
bound. The proof uses the simplicity of primitive zigzags of
length at most twenty (Lemma~\ref{short-zz} and
Corollaries~\ref{ten-character} and~\ref{ipr-character}).

\medskip
\noindent\textit{From local convergence to convergence of characters.}
Let \(q_*:\mathbb C[Y_{30}]\to\mathbb C[X]\) be the quotient
map and \(\tau_X\) the trace extracting the identity coefficient.
Every turn word of length \(s\) can be read in a ball of radius
\(s+1\). The quadratic vertex bound therefore leads to the
weight \((1+s)^2\). For the minimum turn-word length \(\ell(x)\)
of an orbit \(x\), put
\[
 \|B\|_{1,2}=\sum_x|b_x|(1+\ell(x))^2,\qquad
 B=\sum_x b_x\mathbf e_x .
\]
Under any coupling, almost surely
\[
 \sup_{\|B\|_{1,2}\leq1}
 |\chi_{F_N}(B)-\tau_X(q_*B)|\longrightarrow0 .
\]
The supremum allows the test element to vary with \(N\).
For each fixed finite sum \(B\), the error is at most \(K_B/N\)
outside an event of probability \(O_B(N^{-9})\)
(Theorem~\ref{character-limit} and Corollary~\ref{simultaneous}).
This rate is not asserted uniformly on the whole unit ball.

There is also a deterministic statement about the representations.
If \(q_*B=0\) for a finite sum \(B\), then the corresponding
operator on every fullerene has rank bounded in terms of \(B\)
alone, even on arbitrarily long narrow nanotubes. Indeed, away
from the pentagons, turn words with the same graphene image
give the same averaged action even when the local development
fails to be injective. For any sequence of increasing orders with \(b(F)\to\infty\),
the converse holds in normalized rank. An element belongs to
\(\ker q_*\) exactly when its rank divided by \(3N\) tends to
zero. This identifies the graphene algebra inside a quotient
of the product of the finite matrix algebras
(Corollary~\ref{exact-kernel}).

\section{Two-valued actions, group algebras and Hashimoto operators}

An \(n\)-valued group has an associative multiplication
\(X\times X\to\operatorname{Sym}^n(X)\), an identity and an
inverse satisfying the group axioms in their multiset form
\cite{B-06}. We use cyclic examples with the additional
property that every element occurs in a nonnegative power
of a single generator (positive generation, with the
zeroth power allowed). This avoids any ambiguity with
generation allowing inverses (see \cite{K-24} for cyclic
coset examples and their growth).

\subsection{Actions and representations}

Following \cite[Definition 4]{BV-96}, a right action of a
two-valued group \(X\) on a set \(D\) is a map
\[
 D\times X\longrightarrow\operatorname{Sym}^2(D),
 \qquad (d,x)\longmapsto d\circ x,
\]
with
\begin{equation}\label{actionaxiom}
 (d\circ x)\circ y=d\circ(x*y),\qquad d\circ e=[d,d].
\end{equation}
The first equality is in \(\operatorname{Sym}^4(D)\), with
composition extended to multisets. For a left action we write
\(x\circ(y\circ z)=(x*y)\circ z\), with \(e\circ z=[z,z]\). For an algebraic variety, the
action is algebraic when its correspondences have algebraic
graphs. On projective space this is an algebraic
representation in the sense of \cite[Definition 5]{BV-96}.

The group algebra \(\mathbb C[X]\) is the complex vector
space on formal basis elements \(\mathbf e_x\), \(x\in X\),
with finite support and the normalized product
\begin{equation}\label{groupalgebra}
 \mathbf e_x\mathbf e_y=
 \tfrac12(\mathbf e_{z_1}+\mathbf e_{z_2}),
 \quad x*y=[z_1,z_2].
\end{equation}
Here \(e\) denotes the identity of the two-valued group;
it is not a graph edge. The algebra is associative
with unit \(\mathbf e_e\) by the two-valued group axioms
\cite{B-06}. In particular a linear
representation of \(X\) consists of operators satisfying
\[
 \rho(x)\rho(y)=\tfrac12\bigl(\rho(z_1)+\rho(z_2)\bigr),
 \qquad \rho(e)=I.
\]
It extends uniquely to a unital algebra homomorphism
\(\widehat\rho:\mathbb C[X]\to\operatorname{End}(W)\).
For a right action on \(D\), put \(W=\mathbb C^D\)
(the space of all complex-valued functions) and define
\begin{equation}\label{linearize}
 (\rho(x)f)(d)=\tfrac12\sum_{d'\in d\circ x} f(d'),
\end{equation}
where the sum includes multiplicities. The identity
\eqref{actionaxiom} gives the representation formula above.
This is the unbiased probabilistic linearization of a
two-valued action. For a left action one can equivalently
use the linearization on the free vector space with basis
the points of \(D\).

\subsection{The coset construction of an action}

Let \(G\) be a group equipped with an involutive automorphism
\(\theta\), and let \(p:G\to X=G/\langle\theta\rangle\) be the
map to its set of orbits. We write \([x,y]\) for a pair with
multiplicities. The coset construction \cite{B-06} gives
\begin{equation}\label{coset}
 p(g)*p(h)=[p(gh),p(g\theta(h))].
\end{equation}
This is well defined: replacing either representative by its
image under \(\theta\) permutes the results. Both ways of bracketing a triple product yield the four values
\[
 p(g\theta^i(h)\theta^j(k)),\qquad i,j\in\{0,1\}.
\]
Thus associativity holds as an equality in
\(\operatorname{Sym}^4(X)\). Multiplication by \(p(1_G)\) gives
two copies of the other factor, and the inverse of \(p(g)\)
is \(p(g^{-1})\). In fact \(p(1_G)\) occurs in \(p(g)*p(h)\)
precisely when \(h\) lies in the orbit of \(g^{-1}\).

\begin{proposition}\label{coset-action}
For any right \(G\)-set \(D\), the formula
\begin{equation}\label{coset-act}
 d\circ p(g)=[dg,d\theta(g)]
\end{equation}
defines a right action of \(X\) on \(D\). It does not
require an action of \(\theta\) on \(D\).
\end{proposition}
\begin{proof}
Replacing \(g\) by \(\theta(g)\) only exchanges the two
values. Applying first \(p(g)\) and then \(p(h)\) gives
\[
 [dgh,\ dg\theta(h),\ d\theta(g)h,\ d\theta(g)\theta(h)].
\]
Applying the two terms of \eqref{coset} gives the same
multiset, since \(\theta\) is an involutive automorphism.
The identity acts as \([d,d]\).
\end{proof}

The algebra \(\mathbb C[X]\) is naturally identified with
the \(\theta\)-invariant subalgebra of the ordinary group
algebra \(\mathbb C[G]\) (cf.~\cite{B-06}). Explicitly,
\begin{equation}\label{invariant-alg}
 \mathbf e_{p(g)}\longmapsto
 u_{p(g)}=\tfrac12(g+\theta(g)),\qquad
 u_{p(g)}u_{p(h)}
 =\tfrac12\bigl(u_{p(gh)}+u_{p(g\theta(h))}\bigr).
\end{equation}
The orbit sums, including those for singleton orbits, form a basis of the invariant algebra. Under a right \(G\)-action
on \(D\), the ordinary group algebra acts by pullbacks
\(T_g f(d)=f(dg)\). Restriction to \eqref{invariant-alg}
is precisely the representation \eqref{linearize}.
This provides an algebraic realization of
Proposition~\ref{coset-action}, even when the space has no reflection symmetry.

For later use, put \(P_0(A)=[p(1_G)]\) and define
\begin{equation}\label{powers}
 P_{m+1}(A)=P_m(A)*A
\end{equation}
by applying multiplication to each occurrence. There are \(2^m\)
occurrences in \(P_m(A)\). For \(m\geq1\), this multiset consists
of two copies of the ordinary \(m\)-fold product \(A^{*m}\)
(which has \(2^{m-1}\) occurrences). Its normalized multiplicities
are the \(m\)-step transition probabilities from the identity.
In the group algebra, for every \(m\geq0\),
\begin{equation}\label{algebra-power}
 \mathbf e_A^m
 =2^{-m}\sum_{x\in X}\mult_x(P_m(A))\,\mathbf e_x .
\end{equation}

\subsection{Directed edges and the Hashimoto operator}

Let \(\Gamma\) be a connected simple trivalent graph with a
cyclic order of the three incident edges at each vertex
(a ribbon graph). Write \(V(\Gamma)\) for its vertex set
and \(E(\Gamma)\) for its unoriented edge set.
The state space of our walk is
\begin{equation}\label{dart-set}
 D(\Gamma)=\{(u,v):\{u,v\}\in E(\Gamma)\}
          =\coprod_{\epsilon\in E(\Gamma)}
                       \{\epsilon^+,\epsilon^-\}.
\end{equation}
Here \(\epsilon^\pm\) are the two directions of the same
edge \(\epsilon\). For \(d=(u,v)\), write \(o(d)=u\),
\(h(d)=v\) and \(Jd=(v,u)\) for its origin, terminal vertex
and reversal. If \(\Gamma\) has \(N\) vertices, then
\[
 |E(\Gamma)|=3N/2,\qquad |D(\Gamma)|=3N.
\]
The two successors \(Rd,Ld\) are the outgoing edges at \(v\)
other than \(Jd\), distinguished by the cyclic order at \(v\).
Reversing the orientation of the surface exchanges \(R\) and \(L\).
For a quotient graph with parallel edges we retain the edge
label as well as the ordered endpoints in the definition of a
directed edge. Only the reverse of the very edge just traversed
is excluded.

The Hashimoto operator \(H_\Gamma\) \cite{H-89} and the
unbiased Markov operator \(Q_\Gamma\) on the space of
functions \(W_\Gamma=\mathbb C^{D(\Gamma)}\) are
\begin{equation}\label{H}
 (H_\Gamma f)(d)=f(Rd)+f(Ld),\qquad
 Q_\Gamma=\tfrac12H_\Gamma .
\end{equation}
The letters \(R,L,J\) also denote the corresponding
pullback operators on functions. For a finite graph, the entries of the matrix \(H_\Gamma\) are indexed
by pairs of directed edges and equal one precisely when the transition is admissible. Traversing a path
backwards gives \(JRJ=L^{-1}\), \(JLJ=R^{-1}\);
equivalently \(JH_\Gamma J=H_\Gamma^{\mathsf T}\).

For \(m\geq1\), a cyclically non-backtracking closed
walk of length \(m\) is a closed sequence of \(m\)
edges with no immediate reversal, including the
transition from the last edge to the first.
If its first directed edge is \(d\), returning to
that state requires \(m\) turn transitions (the last
transition recovers the first edge). Define the
rooted count and return probability by
\begin{equation}\label{rooted-edge}
 n_m(\Gamma;d)=(H_\Gamma^m)_{dd},\qquad
 c_m(\Gamma;d)=2^{-m}n_m(\Gamma;d).
\end{equation}
For \(m=0\), the identity matrix gives a count of one.
For a finite graph, \(\tr H_\Gamma^m=\sum_d n_m(\Gamma;d)\)
counts cyclically non-backtracking closed walks with a distinguished
initial directed edge. These walks need not be simple. In particular,
\begin{equation}\label{retfinite}
 c_m(\Gamma)=\frac{1}{3N}\sum_{d\in D(\Gamma)}
 c_m(\Gamma;d)=\frac{\tr H_\Gamma^m}{3N\,2^m}.
\end{equation}
The classical edge determinant and Ihara--Bass formula
\cite{I-66,H-89,Bass-92} give
\begin{equation}\label{zeta}
 Z_\Gamma(t)^{-1}
 =\det(I-tH_\Gamma)
 =(1-t^2)^{N/2}\det(I-t\mathsf A_\Gamma+2t^2I),
\end{equation}
where \(\mathsf A_\Gamma\) is the adjacency matrix on
vertices, \(I\) is the identity of the appropriate size,
and \(t\) is a formal variable. As a formal series,
\[
 \log Z_\Gamma(t)=\sum_{m\geq1}\frac{t^m}{m}\tr H_\Gamma^m .
\]
We shall realize \(Q_\Gamma\) as
\(\widehat\rho(\mathbf e_A)=\rho(A)\) for a suitable
marked two-valued group \((X,A)\). Then
\eqref{algebra-power} expresses its entire evolution
in terms of the group algebra.

\section{Chekhov's matrices and the modular two-valued group}

To describe paths on a trivalent fat graph, Chekhov uses the
following matrices \cite[\S6, (6.1)--(6.4)]{Ch-99},
\cite[(2.2), (2.3)]{C-20}:
\[
 X_Z=\begin{pmatrix}0&-e^{Z/2}\\ e^{-Z/2}&0\end{pmatrix},
 \qquad
 R_C=\begin{pmatrix}1&1\\-1&0\end{pmatrix},\qquad
 L_C=\begin{pmatrix}0&1\\-1&-1\end{pmatrix}.
\]
The parameter \(Z\) is the shear coordinate of the traversed
edge. Matrix products encoding these paths enter the formulas
for geodesic functions \cite{CF-99,CM-12,C-20}.

For a finite trivalent fat graph, Chekhov's operator \(T(u)\)
propagates a two-component vector on a directed edge to its
right and left successors with respective weights
\(uR_C X_Z\) and \(uL_C X_Z\), where \(Z\) may vary with
the edge. His determinant formula for the Ihara--Selberg
\(L\)-function \cite[\S6, (6.6), (6.7)]{Ch-99} reads
\[
 L_\Gamma(u)=\det(I-T(u))^{-1}.
\]
Replacing both matrix weights \(R_C X_Z,L_C X_Z\) by the
scalar \(1\) gives \(uH_\Gamma^{\mathsf T}\) on column vectors
of edge amplitudes, or \(uH_\Gamma\) on functions with the
pullback convention of \eqref{H}. This recovers the unweighted
operator in the Hashimoto--Bass formula \eqref{zeta}.
Setting \(Z=0\) has a different effect. It retains two distinct
projective transformations, which we use to define the marked
element of a two-valued group.

At zero shear put
\[
 \mathcal M=\PSL_2(\Z)=\langle r,s\mid r^3=s^2=1\rangle,
 \qquad r=[R_C],\quad s=[X_0].
\]
Indeed \(R_C^3=X_0^2=-I\) and \([L_C]=r^{-1}\);
these are the classical generators of the modular group.
Define
\begin{equation}\label{UV}
 U=rs=\left[\begin{pmatrix}1&-1\\0&1\end{pmatrix}\right],
 \quad
 V=r^{-1}s=\left[\begin{pmatrix}1&0\\-1&1\end{pmatrix}\right].
\end{equation}
These matrices represent the two elementary steps at zero
shear, with the right-action convention for successive steps.
Conjugation by
\[
 S=\begin{pmatrix}0&1\\1&0\end{pmatrix}
\]
induces an involutive automorphism \(\theta_0\) of \(\mathcal M\),
given by \(r\mapsto r^{-1}\), \(s\mapsto s\). In particular
\(\theta_0(U)=V\).

Set
\[
 Y=\mathcal M/\langle\theta_0\rangle,\qquad
 a=p_0(U)=p_0(V),
\]
where \(p_0\) is the orbit map. With the law \eqref{coset},
multiplication by \(a\) combines the two turn steps.

\begin{proposition}\label{modular}
The group \(Y\) is a noncommutative two-valued group.
The elements \(p_0(U)\) and \(p_0(UV)\), the latter occurring
in \(a*a\), do not commute.
\end{proposition}
\begin{proof}
Put \(b=p_0(UV)\). Then
\[
 a*b=[p_0(U^2V),p_0(UVU)],\qquad
 b*a=[p_0(UVU),p_0(UV^2)].
\]
By \eqref{UV}, the two terms to be compared have representatives
\[
 U^2V=\left[\begin{pmatrix}3&-2\\-1&1\end{pmatrix}\right],
 \qquad
 UV^2=\left[\begin{pmatrix}3&-1\\-2&1\end{pmatrix}\right].
\]
They are neither equal projectively nor conjugate by \(S\).
Thus the two multisets differ. Also
\(a*a=[p_0(U^2),p_0(UV)]\).
\end{proof}

\subsection{A complex-shear family of algebraic representations}

Let \(\mathbb P^1(\mathbb C)=\mathbb C\cup\{\infty\}\)
be the complex projective line, with affine coordinates
\(z,w\). Fix a common complex parameter \(Z\) and put \(\xi=e^{-Z}\in\mathbb C^\times\).
The projective matrices \(R_C\) and
\[
 S_\xi=\begin{pmatrix}0&-1\\ \xi&0\end{pmatrix}
       \quad\text{(a projective representative of \(X_Z\))}
\]
have projective orders three and two. Thus
\(\sigma_\xi(r)=[R_C]\), \(\sigma_\xi(s)=[S_\xi]\)
define an ordinary group homomorphism
\(\sigma_\xi:\mathcal M\to\operatorname{PGL}_2(\mathbb C)\).
In particular \(\sigma_1\) is the original modular
representation. The two turn matrices are now
\[
 U_\xi=\begin{pmatrix}\xi&-1\\0&1\end{pmatrix},
 \qquad
 V_\xi=\begin{pmatrix}\xi&0\\-\xi&1\end{pmatrix}.
\]
They represent \(\sigma_\xi(U)\) and \(\sigma_\xi(V)\).
The left-action version of Proposition~\ref{coset-action}
gives an algebraic representation of \(Y\) on the
projective line, in the sense of \cite{BV-96}:
\[
 p_0(g)\circ_\xi z=
 [\sigma_\xi(g)(z),\,\sigma_\xi(\theta_0(g))(z)].
\]
Indeed each graph is the union, with multiplicities,
of the graphs of two projective automorphisms.
In particular
\begin{equation}\label{chekhov-action}
a\circ_\xi z=[\,\xi z-1,\ \xi z/(1-\xi z)\,].
\end{equation}
The equation of this correspondence in affine coordinates is
\begin{equation}\label{chekhov-polynomial}
 (w-\xi z+1)((1-\xi z)w-\xi z)=0 .
\end{equation}
The projective form is the union of the two transformation
graphs, including their values at infinity.
Let \(\mathbb C^{(\mathbb P^1)}\) be the free complex vector
space on the points of the projective line, with basis \(\delta_z\) and finite support. The group algebra of \(Y\)
has the induced representation
\begin{equation}\label{chekhov-alg}
 \widehat\rho_{{\rm Ch},\xi}(\mathbf e_{p_0(g)})\delta_z
 =\tfrac12\bigl(\delta_{\sigma_\xi(g)(z)}+
                  \delta_{\sigma_\xi(\theta_0(g))(z)}\bigr).
\end{equation}
This linearization of the algebraic action uses point
masses, rather than averages of \(2\times2\) matrices.

\subsection{Specializations to graphene and fullerenes}

For \(k\in\{6,30\}\) put
\[
 \mathcal G_k=\Delta(2,3,k)=
   \langle r,s\mid r^3=s^2=(rs)^k=1\rangle,\qquad
 \xi_k=e^{2\pi i/k}.
\]
The letters \(r,s,U=rs,V=r^{-1}s\) also denote their
images in each of these ordinary quotient groups.
Since \(V=sU^{-1}s\), the normal closure of \(U^k\)
is invariant under \(\theta_0\). Let \(\theta_k\) be the
induced involution, \(p_k:\mathcal G_k\to Y_k\) the orbit
map, and define the marked two-valued group
\[
 Y_k=\mathcal G_k/\langle\theta_k\rangle,\qquad
 a_k=p_k(U)=p_k(V).
\]
Here the quotient sign denotes the set of orbits with the
two-valued product \eqref{coset}, not an ordinary group
quotient. The ordinary group quotients and their orbit
maps induce the marked homomorphisms
\[
 (Y,a)\longrightarrow(Y_{30},a_{30}) \longrightarrow(Y_6,a_6)
\]
because \(6\) divides \(30\).

\begin{theorem}\label{complex-specializations}
At \(\xi=1\) the family \eqref{chekhov-action} gives a
faithful algebraic representation of \(Y\).
At \(\xi=\xi_{30}\) and \(\xi=\xi_6\), it factors
through faithful algebraic representations of the
respective groups \(Y_{30}\) and \(Y_6\).
The induced representations of their group algebras
on \(\mathbb C^{(\mathbb P^1)}\) are also faithful.
At \(\xi_6=\omega=e^{\pi i/3}\) a projective change
of coordinates transforms the marked correspondence into
\begin{equation}\label{graphene-projective}
a_6\circ z=[1+\omega z,\ 1+\bar\omega z],
 \quad w^2-(z+2)w+z^2+z+1=0.
\end{equation}
\end{theorem}
\begin{proof}
For \(\xi=\xi_k\), both turn matrices have distinct
eigenvalues with ratio \(\xi_k\) (up to inversion);
their projective order is exactly \(k\). Hence
\(\sigma_{\xi_k}\) factors through \(\mathcal G_k\).

For \(k=6\), the transformations \(U_\omega\) and \(V_\omega\) have a common fixed
point \(-\omega\). The fractional linear transformation
\[
 C(z)=\bar\omega+\frac{\omega^2-1}{z+\omega}
\]
sends it to infinity. Direct substitution yields
\[
 C U_\omega C^{-1}(z)=1+\bar\omega z,\quad
 C V_\omega C^{-1}(z)=1+\omega z .
\]
These affine motions generate the Euclidean triangle
group \(\Delta(2,3,6)\), as established in
Theorem~\ref{quotient} below, so this representation
of the ordinary group is faithful. The sum and product of the two branches give \eqref{graphene-projective}.

For \(k=30\), take determinant-one lifts \(R_C,X_Z\)
with \(Z=-2\pi i/k\). Their traces, and the trace of
their product, are respectively
\(1,0,2\cos(\pi/k)\).
The standard faithful representation of the
orientation-preserving hyperbolic triangle group with
angles \(\pi/3,\pi/2,\pi/k\) in
\(\operatorname{PSL}_2(\mathbb R)\) \cite[Section 2]{T-12}
has lifts with these same three traces, by choosing signs.
Both pairs are irreducible. Indeed, the hyperbolic
triangle rotations have no common fixed point, and
\(U_\xi,V_\xi\) have a common fixed point for
\(\xi\ne1\) only if \(\xi^2-\xi+1=0\).
To see that the traces determine an irreducible pair
up to conjugation over \(\mathbb C\), diagonalize the
first matrix as
\(\operatorname{diag}(\omega,\omega^{-1})\).
The second has trace zero, so write it as
\(\begin{pmatrix}b&c\\d&-b\end{pmatrix}\).
The product trace fixes \(b\); determinant one fixes
\(cd=-1-b^2\), which is nonzero by irreducibility.
A diagonal conjugation then matches both off-diagonal
entries. This proves conjugacy to the faithful
triangle-group representation, hence faithfulness
at \(\xi_{30}\).

Finally \(\sigma_1\) is faithful on \(\mathcal M\).
In a faithful action by projective transformations, any finite set of distinct
group elements has pairwise distinct images of a generic point of
\(\mathbb P^1\): each pair coincides at only finitely many points. For a finite linear combination of orbit
basis elements, apply its operator to \(\delta_z\)
at such a point. Distinct orbits have disjoint support,
so all coefficients vanish if the operator is zero.
This proves faithfulness of each group-algebra
representation, and therefore of the corresponding
two-valued action.
\end{proof}

There is a further distinction between the Euclidean and
hyperbolic specializations. For \(\xi^2-\xi+1\ne0\),
the projective involution represented by
\[
 J_\xi=\begin{pmatrix}1-\xi&1\\\xi&\xi-1\end{pmatrix},
 \qquad J_\xi^2=(\xi^2-\xi+1)I
\]
conjugates \(R_C\) to \(R_C^{-1}\) and \(S_\xi\) to
\(S_\xi\) projectively. Thus it realizes \(\theta_0\)
in the image of \(\sigma_\xi\). At the graphene
specialization \(\xi=\omega\), this matrix becomes
singular, while the two-valued action remains
well defined and faithful by \eqref{graphene-projective}.
Specializing the common parameter in the path matrices gives
representations of the three groups related by the marked
homomorphisms.

\subsection{The Conway tree and the two turn operators}\label{turn-reps}

For any trivalent ribbon graph, let the abstract generator
\(s\) act on \(D(\Gamma)\) by the reversal \(J\), and let
\(r\) cycle the three directed edges with the same terminal
vertex, in the order chosen to give the right turn.
With this right action, the two successors are
\(dU=d(rs)=Rd\) and \(dV=d(r^{-1}s)=Ld\).
This gives a right action of \(\mathcal M\),
since \(s^2=r^3=1\). By Proposition~\ref{coset-action}, \(Y\)
acts on the \emph{whole} directed-edge set \(D(\Gamma)\):
\begin{equation}\label{ribbon-action}
 d\circ p_0(g)=[dg,d\theta_0(g)],\qquad
 d\circ a=[Rd,Ld],
\end{equation}
where the cyclic order is chosen consistently with the
turn convention. Consequently
\begin{equation}\label{hashimoto-rep}
\widehat\rho_\Gamma:\mathbb C[Y]\longrightarrow
 \operatorname{End}(\mathbb C^{D(\Gamma)}),\quad
 \widehat\rho_\Gamma(\mathbf e_a)=\tfrac12H_\Gamma.
\end{equation}

\paragraph{The universal covering tree.}
The Conway topographic tree \(\mathcal T\), dual to the Farey
tessellation \cite{BV-19}, has the following description in
our conventions. Its directed edges are the elements of
\(\mathcal M\). The edge \(g\) runs from \(gs\langle r\rangle\)
to \(g\langle r\rangle\), its reverse is \(gs\), and the cyclic
order at its terminal vertex is given by \(g,gr,gr^2\).
This is a tree because \(\mathcal M=C_3*C_2\). Indeed, its
barycentric subdivision is the coset tree with vertex classes
\(g\langle r\rangle\) and \(g\langle s\rangle\), joined by
the edge indexed by \(g\). The generators give connectedness,
and a cycle would give a nonempty reduced word representing
the identity in the free product.

The universal covering of a connected trivalent ribbon graph
\(\Gamma\) by \(\mathcal T\) is classical. For the equivalent
bipartite description, see Uluda\u{g}, Zeytin and Durmu\c{s}
\cite[p.~450]{UZD-17}. Subdividing each edge once gives their
two vertex classes of degrees two and three. Suppressing the
vertices of degree two in the covering tree gives \(\mathcal T\).

For clarity, fix \(d_0\in D(\Gamma)\). On directed edges the
covering \(\pi_\Gamma\colon\mathcal T\to\Gamma\) is given by
\(g\mapsto d_0g\). This map respects reversal and maps each triple
of incoming edges bijectively onto the corresponding triple in
\(\Gamma\), preserving cyclic order. It is onto by connectedness.
Its fibres are the right cosets \(Kg\), where
\(K=\{h\in\mathcal M:d_0h=d_0\}\). Left multiplication by \(K\)
gives the covering transformations and commutes with the right
action of \(\mathcal M\).

Preservation of cyclic order immediately gives
\[
 \pi_\Gamma R_{\mathcal T}=R_\Gamma\pi_\Gamma,\qquad
 \pi_\Gamma L_{\mathcal T}=L_\Gamma\pi_\Gamma .
\]
Thus the pullback \(\pi_\Gamma^*f=f\circ\pi_\Gamma\) on functions
on directed edges satisfies
\(H_{\mathcal T}\pi_\Gamma^*=\pi_\Gamma^*H_\Gamma\).
The new point here is the interpretation of this relation
in terms of the full two-valued group algebra \(\mathbb C[Y]\).

\begin{proposition}[Directed-edge representations on the Conway tree]\label{conway-cover}
For every connected trivalent ribbon graph \(\Gamma\), the pullback
\(\pi_\Gamma^*\colon\mathbb C^{D(\Gamma)}\to\mathbb C^{D(\mathcal T)}\)
on all complex-valued functions satisfies
\[
 \widehat\rho_{\mathcal T}(B)\pi_\Gamma^*
 =\pi_\Gamma^*\widehat\rho_\Gamma(B)
 \qquad (B\in\mathbb C[Y]).
\]
For graphene, infinite nanotubes and fullerenes, the resulting
representations are therefore equivalent to restrictions of the
faithful representation \(\widehat\rho_{\mathcal T}\)
to the respective subspaces of functions constant on each fibre.
\end{proposition}
\begin{proof}
For \(h\in\mathcal M\), the identity
\(\pi_\Gamma(gh)=\pi_\Gamma(g)h\) gives
\[
 T_h^{\mathcal T}\pi_\Gamma^*=\pi_\Gamma^*T_h^\Gamma,
 \qquad (T_h^\Gamma f)(d)=f(dh).
\]
Averaging over \(h\) and \(\theta_0(h)\) proves the assertion for
\(\mathbf e_{p_0(h)}\), and linearity gives it for every \(B\in\mathbb C[Y]\).
Since \(\pi_\Gamma\) is onto, its pullback identifies
\(\mathbb C^{D(\Gamma)}\) with the functions constant on each fibre.
Finally, the right action on \(D(\mathcal T)\) is regular.
Evaluating the action of each basis element at the identity edge
gives linearly independent functionals, since the corresponding
orbit averages have disjoint supports. Hence
\(\widehat\rho_{\mathcal T}\) is faithful.
\end{proof}

\paragraph{The universal transition graph.}
The vertices and unoriented edges of the Conway tree correspond
to lax superbases and lax bases of \(\Z^2\), respectively~\cite{BV-19}.
Let \(\mathsf{D}_\Gamma\) have vertex set \(D(\Gamma)\) and arrows
\(d\to Rd\) and \(d\to Ld\). Each vertex has two incoming and two
outgoing arrows, hence degree four when orientations are forgotten
and multiplicities retained. For a loopless graph, at each vertex the
three incoming and three outgoing edges give six states. The
allowed transitions form a hexagon in the underlying undirected
graph. They give \(K_{3,3}\) with the three reversal pairs removed.
In particular, \(d\) and \(Jd\) are opposite in this hexagon.

On the Conway tree the transition graph is the directed Cayley graph
\[
 \mathsf{D}_{\mathcal T}=
 \operatorname{Cay}^{\to}(\mathcal M;U,V),
 \qquad g\longrightarrow gU,\ gV .
\]
The covering above induces a surjection
\(\mathsf{D}_{\mathcal T}\to\mathsf{D}_\Gamma\), \(g\mapsto d_0g\),
bijective on incoming and on outgoing arrows at each state.
The same construction applies to any covering preserving cyclic
orders. For graphene and fullerenes the map factors through the
directed Cayley graphs of \(\mathcal G_6\) and \(\mathcal G_{30}\),
respectively, by the facial relations. The two successors give
the action of \(a\) in \eqref{ribbon-action}. The tree is the
universal cover of \(\Gamma\), whereas its transition graph
already contains the local hexagons.

\paragraph{The two-valued group of lax vectors.}
The complementary domains of the Conway tree correspond to primitive lax vectors
\cite{BV-19}. Write \(\mathcal L=\Z^2/\{\pm1\}\) for the
commutative two-valued group of Buchstaber and Veselov, with
\[
 [u]*[v]=\bigl[[u+v],[u-v]\bigr].
\]
The modular group acts on \(\mathcal L\) by automorphisms via
\([u]\cdot g=[g^{-1}u]\). Formula~\eqref{coset-act} therefore gives
an action of the noncommutative two-valued group \(Y\) on
\(\mathcal L\) and on the subset \(\mathcal P\) of primitive classes.
For any primitive \(u_0\) the map
\[
 D(\mathcal T)=\mathcal M\longrightarrow\mathcal P,
 \qquad g\longmapsto[g^{-1}u_0]
\]
is an equivariant surjection of \(Y\)-sets. Indeed, every primitive
vector extends to an integral basis of determinant one, and the
map commutes with the right modular action. The action of \(Y\)
on \(\mathcal P\) is faithful. For distinct modular elements with
matrix representatives \(A,B\), equality \([Au]=[Bu]\) confines
\(u\) to the union of the proper subspaces \(\ker(A-B)\) and \(\ker(A+B)\). A primitive vector of the form \((1,n)^{\mathsf T}\)
avoids any finite union of such subspaces for all but finitely
many \(n\). Applying this to the inverse matrices in two distinct
orbits separates their actions.

The preceding map relates the state spaces. A separate construction
gives surjective homomorphisms of two-valued groups
\[
 Y\twoheadrightarrow C_6/\{\pm1\}\twoheadleftarrow\mathcal L,
 \qquad C_6=\Z/6\Z .
\]
Indeed, abelianization sends \(r\) to \(2\) and \(s\) to \(3\).
It takes \(\theta_0\) to inversion, so the induced map sends \(a\)
to \([1]\). For the second map one may choose the first coordinate
modulo six, which respects negation. This choice depends on the basis.

\paragraph{The two representations.}
The correspondence \eqref{chekhov-action} and the operator
\(H_\Gamma/2\) realize the same marked element \(a\in Y\).
More precisely, the linearization \eqref{chekhov-alg} and the
directed-edge representation \eqref{hashimoto-rep} are both representations
of the same algebra \(\mathbb C[Y]\).
For graphene and fullerenes the facial relations give the
quotients \(Y_6\) and \(Y_{30}\), respectively. Theorem~\ref{complex-specializations}
realizes these quotients faithfully on the projective line.
On directed edges their marked elements give the transition
operators of the walks. In the finite case the character also
records the multiplicities of zigzag lengths through the orbits
of alternating words (Theorem~\ref{zigzag-character}).

\section{Graphene: canonical homomorphism and faithful action}

Let \(\HH\) be the unit-edge honeycomb graph in the complex
plane, with reference directed edge \(e_*=(0,1)\). Put
\[
 \omega=e^{\pi i/3},\quad a_1=1+\omega,\quad
 a_2=1+\overline\omega,\quad
 \Lambda=\Z a_1+\Z a_2.
\]
The two vertex sublattices are \(\Lambda\) and \(1+\Lambda\).
Write \((z,u)\) for the affine motion \(t\mapsto z+ut\), and
also for the directed edge from \(z\) to \(z+u\) when the
motion preserves the honeycomb. Composition is
\begin{equation}\label{affine}
 (z,u)(w,v)=(z+uw,uv).
\end{equation}
The two fundamental step motions are
\[
 g_L=(1,\omega),\quad g_R=(1,\overline\omega),\quad
 G=\langle g_L,g_R\rangle .
\]
The two motions rotate through opposite angles of \(\pi/3\)
about the centres of the hexagons incident to \(e_*\), and
\begin{equation}\label{translations}
 g_L^6=g_R^6=1,\quad g_Lg_R=(a_1,1),\quad g_Rg_L=(a_2,1).
\end{equation}

\begin{theorem}\label{quotient}
There is a surjective homomorphism
\(\pi:\mathcal M\to G\) determined by
\[
 \pi(s)(t)=1-t,\quad \pi(r)(t)=1+\omega^2(t-1).
\]
Its kernel is the normal closure of \((rs)^6\).
It sends \(U\) to \(g_R\) and \(V\) to \(g_L\). Reflection
in the real axis induces an involution \(\theta\) of \(G\)
such that \(\pi\theta_0=\theta\pi\).
Consequently there is a canonical surjective homomorphism
of marked two-valued groups
\begin{equation}\label{can}
 (Y,a)\longrightarrow (X,A),\quad
 X=G/\langle\theta\rangle\simeq Y_6,\quad A=p(g_L)=p(g_R).
\end{equation}
\end{theorem}
\begin{proof}
The stated affine motions have orders two and three,
and their products give
\[
 \pi(rs)(t)=1+\bar\omega t,\qquad
 \pi(r^{-1}s)(t)=1+\omega t.
\]
The image is \(G\) by definition. The three points
\(1/2,1,\bar\omega\) form a Euclidean triangle with angles
\(\pi/2,\pi/3,\pi/6\), respectively.
The indicated rotations and \(\pi((rs)^{-1})\) generate
its orientation-preserving triangle group. Thus the
standard presentation of the Euclidean triangle group
\cite[Proposition 2.2.2]{RV-23} shows
\[
 G=\Delta(2,3,6)=
 \langle r,s\mid r^3=s^2=(rs)^6=1\rangle
\]
with the generators understood as their images.
Complex conjugation fixes \(\pi(s)\) and inverts \(\pi(r)\).
The equivariant map \(\pi\) therefore induces the orbit map
in \eqref{can}, which preserves both entries of \eqref{coset}
with their multiplicities. In particular the identification
\(X\simeq Y_6\) sends \(a_6\) to \(A\).
\end{proof}

The action of \(G\) on directed honeycomb edges is simply
transitive. To see this, the motions \(g_L,g_R\) preserve the
two-sublattice description of \(\HH\). By \eqref{translations}
they generate all translations by \(\Lambda\), and the powers
of \(g_L\) supply each of the six headings. Edges with a fixed
heading differ by translations in \(\Lambda\), and an
orientation-preserving isometry fixing both endpoints of a
directed edge is the identity. Thus \(g\mapsto g(e_*)\)
identifies \(G\) with the directed edges of graphene.
Starting from the edge \((z,u)\), the next edges are
\((z+u,\omega u)\) and \((z+u,\bar\omega u)\). Equivalently,
one right-multiplies by \(g_L\) or \(g_R\).

\begin{theorem}\label{graphene-action}
Under the identification \(D(\HH)\simeq G\) determined
by the reference directed edge, \(X=G/\langle\theta\rangle\)
has a faithful two-valued action on the whole directed-edge
set:
\begin{equation}\label{graphene-act}
 h\circ p(g)=[hg,h\theta(g)].
\end{equation}
Its marked element \(A=p(g_L)=p(g_R)\) acts by the two
non-backtracking steps. The map \(p:G\to X\) is equivariant
for this action and the regular right action of \(X\) on itself:
\begin{equation}\label{walk}
 p(h\circ p(g))=p(h)*p(g),\qquad
 p(h)*A=[p(hg_L),p(hg_R)].
\end{equation}
The induced algebra homomorphism
\(\widehat\rho_{\HH}:\mathbb C[X]\to
\operatorname{End}(\mathbb C^{D(\HH)})\) is faithful and
sends \(\mathbf e_A\) to \(H_{\HH}/2\).
\end{theorem}
\begin{proof}
The formula for the action is Proposition~\ref{coset-action}
applied to the regular right \(G\)-set. Evaluating at the
reference edge \(h=1_G\) recovers the orbit of \(g\) from
\([g,\theta(g)]\), proving faithfulness. Equivariance is
exactly \eqref{coset}. To check faithfulness of the algebra
representation, evaluate its operator at the reference edge
on all functions. The contributions from distinct orbit
basis elements are supported on disjoint orbits of \(G\),
so a linear combination acts as zero only if all its
coefficients vanish. The operator on the marked element
is \eqref{H}.
\end{proof}

Thus there are two levels: an actual two-valued action on
all directed edges, and its regular quotient action on
\(X\) itself. The latter is sufficient to compute planar
return probabilities, because the reference edge is fixed
by the reflection, but the former retains the two branches
on the full lattice.

\subsection{Integral multiplication law and finite quotients}

We now introduce integral coordinates on the group of motions.
Use the affine motions
\[
 t\longmapsto 2+v_1a_1+v_2a_2+\omega^j(t-2),
 \qquad v=(v_1,v_2)^T\in\Z^2,\quad j\in\Z/6\Z.
\]
Rotation about the real hexagon centre \(2\) by \(\pi/3\)
belongs to \(G\): it is the product of translation by
\(a_2-a_1\) and \(g_L\). Together with the translations it
generates \(G\). Hence these coordinates identify
\(G=\Z^2\rtimes C_6\), and the operations are
\[
 (v,j)(w,k)=(v+M^jw,j+k),\qquad \theta(v,j)=(Sv,-j),
 \qquad M=\begin{pmatrix}1&1\\-1&0\end{pmatrix}.
\]
Here \(M^6=I\), \(S^2=I\), and \(SMS=M^{-1}\).

Write \(\langle v,j\rangle\) for the orbit of \((v,j)\).
The law \eqref{coset} gives the explicit formula
\begin{equation}\label{law}
 \langle v,j\rangle*\langle w,k\rangle
 = [ \langle v+M^jw,j+k\rangle,\, \langle v+M^jSw,j-k\rangle ].
\end{equation}
The identity is \(\langle 0,0\rangle\) and the inverse of
\(\langle v,j\rangle\) is \(\langle -M^{-j}v,-j\rangle\).
The matrix \(M\) coincides with \(R_C\) above, but
here it acts on the translation lattice and has order six,
rather than its projective order three.

\begin{theorem}\label{cyclic}
The two-valued group \(X\) with law \eqref{law} is cyclic
and noncommutative. Its generator is
\(A=\langle 1,-1;1\rangle\), where the semicolon separates
the translation coordinates from the heading.
For every integer \(n\geq2\), reduction of the two integer
coordinates modulo \(n\) gives a finite cyclic noncommutative
two-valued group
\[
 X_n=\bigl((\Z/n\Z)^2\rtimes C_6\bigr)/\langle\theta\rangle
\]
with
\begin{equation}\label{order}
 |X_n|=3n^2+n.
\end{equation}
The reduction maps \(X\to X_n\) are surjective homomorphisms
of marked two-valued groups.
\end{theorem}
\begin{proof}
In these coordinates \(g_L=(1,-1;1)\) and
\(g_R=(-1,1;-1)\), by \eqref{affine}. Since both have
order six, every element of \(G=\langle g_L,g_R\rangle\)
is a positive word in these generators, or is the identity.
By \eqref{walk} and \eqref{powers}, every orbit occurs
in some power of \(A\).

Let \(B=\langle1,0;0\rangle\). Directly from \eqref{law},
\[
 \begin{aligned}
 A*A&=[\langle1,-2;2\rangle,\ B],\\
 A*B&=[\langle2,-2;1\rangle,\ \langle2,-1;1\rangle],\\
 B*A&=[\langle2,-1;1\rangle,\ \langle1,0;1\rangle].
 \end{aligned}
\]
The products differ because each orbit containing a representative
with heading \(1\) has exactly one such representative.
The products remain distinct after reduction modulo every \(n\geq2\)
(the first coordinates \(2\) and \(1\) are distinct).
The equivariant reduction modulo \(n\) preserves the
two-valued law and cyclicity. It remains to count orbits.
There are \(6n^2\) elements before taking orbits; the
fixed points satisfy \(j=-j\) in \(C_6\) and \(v=Sv\).
There are \(2n\) such points. The orbit count is
\((6n^2+2n)/2\).
\end{proof}

Thus we obtain the chain of marked group homomorphisms
and the associated chain of group-algebra homomorphisms
\[
 \begin{gathered}
 (Y,a)\longrightarrow (X,A)\longrightarrow(X_n,A_n),\\
 \mathbb C[Y]\longrightarrow\mathbb C[X]
       \longrightarrow\mathbb C[X_n].
 \end{gathered}
\]
On toroidal graphene the edge action factors through
\(X_n\), as does its linearization. Both are faithful as
actions of \(X_n\) and its group algebra, respectively:
this follows by evaluation at the reference edge.
The noncommuting factor \(B\) already occurs in the
square of a cyclic generator.

\subsection{Return probabilities and the Ihara zeta function}

Let \(\nu_m(x)=2^{-m}\mult_x(P_m(A))\). By \eqref{walk},
\(\nu_m\) is the projected \(m\)-step law starting from the
reference edge. Since the identity orbit is a singleton,
the graphene directed-edge return probability, independent
of the reference edge, is
\begin{equation}\label{retH}
 c_m(\HH)=2^{-m}\mult_e(P_m(A)).
\end{equation}
For example, \(c_6(\HH)=2/2^6=1/32\), from \(L^6,R^6\),
the two facial hexagons. These are the only six-step returns
because the girth is six and every six-cycle is a face.

Let \(\Gamma_n=\HH/(n\Lambda)\) be the toroidal graphene
graph with \(2n^2\) vertices and \(6n^2\) directed edges.
For \(n\geq2\) this quotient preserves the three edge
incidences at every vertex. Its directed edges are identified
with \(G_n=(\Z/n\Z)^2\rtimes C_6\).
The same reasoning applies to \(A_n\in X_n\).
Put \(M_m^{(n)}=\mult_e(P_m(A_n))\). Right multiplication
by a word fixes a directed edge in \(G_n\) precisely when
its product is the identity. Thus
\begin{equation}\label{zetan}
 \begin{aligned}
 \tr H_{\Gamma_n}^m&=6n^2M_m^{(n)},\\
 Z_{\Gamma_n}(t)&=
 \exp\left(6n^2\sum_{m\geq1}\frac{M_m^{(n)}}{m}t^m\right).
 \end{aligned}
\end{equation}
Thus the multiplicities in a finite cyclic noncommutative
two-valued group determine the Ihara zeta function of toroidal
graphene. In particular \eqref{zeta} relates these multiplicities
to the ordinary adjacency spectrum.

\section{Graphene spectra and cylindrical graphene}

\subsection{Spectral reconstruction and the Bessel identity}
Put \(M_m=\mult_e(P_m(A))\). Let \(\mu_{\HH}\) be the
adjacency spectral measure per vertex of infinite
graphene, equally weighted on the two sublattices. For each
fixed \(m\), \(M_m^{(n)}=M_m\) for sufficiently large \(n\):
a path of bounded length cannot wind round a sufficiently
large translation period. The same locality argument gives
convergence of all normalized adjacency moments on
\(\Gamma_n\) to those of \(\HH\). Divide
\eqref{zeta} and \eqref{zetan} in logarithmic form by the
number \(2n^2\) of vertices and pass coefficientwise to the
limit. We obtain the exact identity
\begin{equation}\label{spectralbridge}
 3\sum_{m\geq1}\frac{M_m}{m}t^m = -\frac12\log(1-t^2)
-\int \log(1-\lambda t+2t^2)\,d\mu_{\HH}(\lambda).
\end{equation}
It holds as a formal power series, and analytically for
sufficiently small \(t\). Each
ordinary adjacency moment can be recovered recursively,
since the coefficient of \(\int\lambda^m\,d\mu_{\HH}\)
on the right at degree \(m\) is \(1/m\).
For instance, the planar counts \(M_6,M_{10},M_{12},M_{14}\)
are \(2,10,22,84\), respectively, obtained either from
\eqref{spectralbridge} or by iterating the two turn motions.

In the two-sublattice Fourier representation the adjacency
matrix has off-diagonal entries \(1+e^{i\alpha}+e^{-i\beta}\)
and its conjugate, with \(\alpha,\beta\) independent uniform
angles. Its eigenvalues are
\[
 \lambda_\pm=\pm|1+e^{i\alpha}+e^{-i\beta}|,\qquad
 \lambda_\pm^2=3+2(\cos\alpha+\cos\beta+\cos(\alpha+\beta)).
\]
There is also a \emph{commutative} two-valued group in this
formula: the circle modulo inversion, in the coordinates
\(u=2\cos\alpha,\ v=2\cos\beta\), has multiplication
\[
 u*v=[2\cos(\alpha+\beta),\,2\cos(\alpha-\beta)].
\]
The two values \(w\) are the roots of
\begin{equation}\label{cosine-law}
 w^2-uvw+u^2+v^2-4=0.
\end{equation}
Given \(u,v\) obtained from independent uniform angles,
each branch is chosen with probability \(1/2\), counting
coincident values with multiplicity.
Consequently the squared eigenvalue has the law of
\(3+u+v+w\), where \(w\) is sampled from \(u*v\).
This commutative two-valued law is distinct from
the noncommutative group \(X\) encoding directed walks.

Let \(I_j\) denote the modified Bessel function
of the first kind. Fourier expansion of
\(e^{x\lambda^2/2}\) gives
\[
 \int e^{x\lambda^2/2}\,d\mu_{\HH}(\lambda)
   =e^{3x/2}\sum_{j\in\Z}I_j(x)^3 .
\]
On the other hand, writing \(P=1+e^{i\alpha}+e^{-i\beta}\),
we have \(\lambda_\pm^{2k}=P^k\overline P^{\,k}\).
Only matching exponent pairs in the two multinomial expansions
contribute to the constant Fourier coefficient. Thus
\[
 \int\lambda^{2k}\,d\mu_{\HH}(\lambda)
 =\sum_{i+j+h=k}\binom{k}{i,j,h}^{\!2}.
\]
Using \(I_0(\sqrt{2xt})=\sum_{i\geq0}(xt/2)^i/(i!)^2\)
and \(\int_0^\infty e^{-t}t^k\,dt=k!\) recovers
\begin{equation}\label{bessel}
 e^{3x/2}\sum_{j\in\Z}I_j(x)^3
 =\int_0^\infty I_0(\sqrt{2xt})^3e^{-t}\,dt,
 \qquad x\in\mathbb C.
\end{equation}
This is Theorem~4 of \cite{BBCKS-25}, here interpreted
through \eqref{cosine-law} and connected by
\eqref{spectralbridge} to the non-backtracking multiplicities.
The series and integral converge absolutely for every
complex \(x\) (the integral is bounded on compact \(x\)-sets
by a constant times \(e^{-t+O(\sqrt{t})}\)).
No group homomorphism between the two distinct
two-valued laws is needed.

\subsection{Infinite nanotubes, winding and reconstruction}

Let \(\tau\ne0\) belong to \(\Lambda\). The infinite nanotube
\(\HH_\tau=\HH/\Z\tau\) is the cylindrical quotient of graphene,
with the natural directed edge incidences
(cf.~\cite[Definition 2.7.3]{BE-17}). In group coordinates, its directed edges correspond to the right cosets \(T_\tau\backslash G\),
where \(T_\tau=\{(j\tau,1):j\in\Z\}\). Right multiplication
by \(G\) is well defined on this set, so that the original
two-valued group \(X\) acts by
\[
 T_\tau h\circ p(g)=[T_\tau hg,T_\tau h\theta(g)].
\]
No reflection invariance of \(T_\tau\) is needed. This is
another representation of \(\mathbb C[X]\) with its marked
basis element acting as \(H_{\HH_\tau}/2\).
For a directed edge of the quotient fix a lift \((z,u)\) and set
\[
 \eta=u^{-1}\tau,\qquad T_\eta=\{(j\eta,1):j\in\Z\}\subset G .
\]
If a word has product \(h=(d,v)\) in the affine coordinates
\eqref{affine}, its lifted endpoint is \((z+ud,uv)\).
It returns to the initial edge of the cylinder precisely when
\(h\in T_\eta\).

\begin{proposition}\label{tube}
For \(x\in X\) let \(\mathcal O_x=p^{-1}(x)\subset G\).
The return probability on the infinite nanotube is
\begin{equation}\label{tuberet}
 c_m(\HH_\tau;(z,u))=
 \sum_{x\in X}\nu_m(x)\,
 \frac{|\mathcal O_x\cap T_\eta|}{|\mathcal O_x|}.
\end{equation}
This holds for every chirality, without assuming
\(\theta(T_\eta)=T_\eta\).
\end{proposition}
\begin{proof}
The unbiased product distribution of \(m\) choices of
\(g_L,g_R\) is invariant under \(\theta\), which exchanges
these generators. Its push-forward is \(\nu_m\). Thus, conditional on a given orbit, the distribution is uniform on its distinct elements. The return criterion gives
\eqref{tuberet}.
\end{proof}

For a word read in chronological order, assign signs
\(\epsilon_i=1\) for \(L\) and \(\epsilon_i=-1\) for \(R\). Put
\(s_0=0\) and \(s_j=\epsilon_1+\cdots+\epsilon_j\).
Its motion is
\begin{equation}\label{word}
 g_{\epsilon_1}\cdots g_{\epsilon_m}
  =\left(\sum_{j=0}^{m-1}\omega^{s_j},\,\omega^{s_m}\right),
 \quad g_1=g_L,\quad g_{-1}=g_R.
\end{equation}
By a symmetry of the tiling we may take \(\tau=pa_1+qa_2\),
where \(p\geq q\geq0\) and \(k=p+q>0\). We retain distinct
edge incidences in the quotient. In particular, for \((p,q)=(1,0)\)
two edges with the same endpoints remain distinct, and only
the reverse of the edge just traversed is forbidden.
Write \(|B|\) for the number of vertices of a ball \(B\).

\begin{proposition}\label{first-radius}
For every vertex \(v\) of \(\HH_\tau\) the following assertions hold.
\begin{enumerate}
\item For each integer \(r\geq0\),
\[
 B_{\HH_\tau}(v,r)\cong B_{\HH}(o,r)
 \quad\Longleftrightarrow\quad r<k .
\]
\item At the first radius at which the balls differ,
\[
 |B_{\HH}(o,k)|-|B_{\HH_\tau}(v,k)|=q+1 .
\]
\item A shortest essential closed walk through \(v\) has length
\(2k\). If the quotient graph is simple, every such walk is a
simple cycle, and the number of these cycles through \(v\),
counted without orientation, is
\[
 M(p,q)=\binom{k}{p}=\binom{k}{q}.
\]
\end{enumerate}
\end{proposition}
\begin{proof}
Write \(A_z=z\), \(B_z=1+z\) for \(z\in\Lambda\). The neighbours
of \(A_z\) are \(B_z,B_{z-a_1},B_{z-a_2}\).
Translations in \(\Lambda\) and the half-turn \(t\mapsto1-t\)
act transitively on the vertices and descend to the cylinder,
since the half-turn sends \(\tau\) to \(-\tau\). We can therefore
take \(x=A_0\) as a lift of \(v\).

Two successive steps from either sublattice give zero displacement
or one of
\[
 \pm a_1,\qquad \pm a_2,\qquad \pm(a_1-a_2).
\]
Each pair changes
the sum of the lattice coordinates by at most one in absolute
value. A path from \(x\) to \(x+s\tau\) has even length and
requires at least \(|s|k\) pairs. Taking \(|s|p\) pairs in the
first lattice direction and \(|s|q\) in the second, with the sign
of \(s\), attains the bound. Hence for every lift \(x\),
\[
 d_{\HH}(x,x+s\tau)=2|s|k,\qquad s\in\Z .
\]
The projection maps the planar ball onto the quotient ball by
path lifting. For \(r<k\) the distance formula gives injectivity.
Every edge incident with a vertex at distance less than \(r\)
lifts within the ball. No edge joins vertices at distance exactly
\(r\) from the root, since the quotient is bipartite. Thus the
induced balls agree.

On a shortest path from \(A_0\) to \(A_\tau\) each pair must
increase the coordinate sum by one. The only possibilities are
\[
 A_z\longrightarrow B_z\longrightarrow A_{z+a_j},
 \qquad j=1,2.
\]
There are \(\binom{k}{p}\) such paths, since the first choice
occurs \(p\) times and the second \(q\) times. An essential closed
walk lifts to a path with \(s\ne0\), so its minimum length is
\(2k\), attained only for \(s=\pm1\). No two vertices of a shortest
path other than its endpoints can have the same projection, by
the distance formula. Concatenating the path with its translate
gives a shortest path of length \(4k\), so there is no reversal
at the join. In a simple quotient each unoriented shortest
essential cycle through \(v\) has exactly one orientation whose
lift from \(x\) ends at \(x+\tau\). This proves the cycle count.

At radius \(k\), each non-singleton fibre in the planar ball is
a pair \(y,y-\tau\), since a displacement of \(2\tau\) or more
would require distance at least \(4k\). For each such pair,
\[
 2k=d_{\HH}(x,x+\tau)
 \leq d_{\HH}(x,y)+d_{\HH}(y,x+\tau)\leq 2k .
\]
Thus \(y\) is a midpoint of a shortest path from \(x\) to \(x+\tau\).
Conversely, each such midpoint gives one pair, with \(y\) uniquely
specified by the choice of \(+\tau\).

Put \(h=\lfloor k/2\rfloor\). After \(h\) pairs the possible
lattice coordinates are
\[
 z_i=ia_1+(h-i)a_2,\qquad h-q\leq i\leq h .
\]
Indeed \(q\leq h\leq p\), and every such prefix can be completed
using the remaining \(p-i\) and \(q-h+i\) pairs. The midpoints
are \(A_{z_i}\) for even \(k\) and \(B_{z_i}\) for odd \(k\),
since the first step of each pair is forced. There are \(q+1\)
distinct midpoints. Each identification reduces the vertex count
by one, and the same pairs remain identified for every \(r\geq k\).
This proves the first two assertions.
\end{proof}

\begin{corollary}[Reconstruction from ball sizes]\label{ball-recovery}
The numbers of vertices in the balls about any one vertex of
\(\HH_\tau\) determine the normalized parameters \((p,q)\).
\end{corollary}
\begin{proof}
Let \(k\) be the first radius at which the vertex count differs
from the planar count, and let \(\delta\) be the planar count
minus the cylindrical count at that radius. Proposition~\ref{first-radius}
gives \(q=\delta-1\) and \(p=k-\delta+1\).
\end{proof}

\begin{corollary}[Reconstruction from return probabilities]\label{tube-recovery}
Let \(e_*\) also denote the image of the reference edge
\(A_0\to B_0\) in the normalized cylinder. For any vertex \(v\), put
\[
 \overline c_m(\HH_\tau)=\frac13\sum_{o(d)=v}c_m(\HH_\tau;d).
\]
This average is independent of \(v\). For \(0\leq m<2k\) every
directed edge has the planar return probability \(c_m(\HH)\).
At \(m=2k\) we have
\begin{equation}\label{gap}
\begin{aligned}
 c_{2k}(\HH_\tau;e_*)-c_{2k}(\HH)
   &=4^{-k}\binom{k}{q},\\
 \overline c_{2k}(\HH_\tau)-c_{2k}(\HH)
   &=\frac{2}{3\cdot4^k}\binom{k}{q}.
\end{aligned}
\end{equation}
Either sequence determines \((p,q)\). The second requires no
choice of a distinguished edge.
\end{corollary}
\begin{proof}
The symmetries in the proof of Proposition~\ref{first-radius}
preserve the walk and act transitively on vertices. A return
after \(m\) turns lifts to a walk of \(m\) edges between the
origins of the initial and final directed edges, with the final
edge a translate of the initial edge by \(s\tau\).
The terms with \(s=0\) give exactly the planar returns.
For \(s\ne0\) the distance formula requires \(m\geq2k\).

At \(m=2k\), each shortest path from \(A_0\) to \(A_\tau\)
starts along \(e_*\) and admits the translated initial edge as
its next edge, by the concatenation argument above. By
\eqref{translations} its turn word consists of \(p\) blocks \(LR\)
and \(q\) blocks \(RL\) in arbitrary order. A shortest path to
\(A_{-\tau}\) must instead start along \(A_0\to B_{-a_j}\)
for \(j=1\) or \(2\). Thus exactly \(\binom{k}{q}\) additional
words return to \(e_*\), each with probability \(4^{-k}\).

For the average, both displacements contribute. Reversal followed
by translation gives a bijection between the two sets of shortest
paths. Together they give \(2\binom{k}{q}\) returns summed over
the three outgoing edges, proving the second equality. Equivalently,
the three additional counts in the order \(B_0,B_{-a_1},B_{-a_2}\)
of the lifted endpoints are
\[
 \binom{k}{q},\qquad \binom{k-1}{q},\qquad \binom{k-1}{p},
\]
where a binomial coefficient is zero if its lower index exceeds
its upper index. Indeed, for displacement \(-\tau\) the first
pair contributes \(-a_j\), leaving \(k-1\) pairs to arrange.

In either sequence the first discrepancy gives \(2k\).
Equation~\eqref{gap} then gives \(\binom{k}{q}\), which determines
\(q\) uniquely since \(\binom{k}{j}\) increases strictly for
\(0\leq j\leq\lfloor k/2\rfloor\). Finally \(p=k-q\).
\end{proof}

The cylindrical return probabilities in \eqref{gap} are diagonal
entries of
\(\widehat\rho_{\HH_\tau}(\mathbf e_A)^m\) or their averages
over the three outgoing edges. Thus the same marked two-valued
group distinguishes the normalized cylinders through its actions.
For example, at \(k=6\) the two counts are
\[
\begin{array}{c|rrrr}
 (p,q)&(6,0)&(5,1)&(4,2)&(3,3)\\ \hline
 \delta=q+1&1&2&3&4\\
 M(p,q)=\binom{6}{q}&1&6&15&20
\end{array}
\]
For a simple quotient the shortest essential cycles are balanced, since each block
contains one turn of each kind. For \(q=0\) the cyclic word
alternates, giving a zigzag. For \(q>0\) a change of block type
produces two consecutive equal turns (see Section~\ref{zigzags}).
Longer winding walks need not be simple.

\section{Fullerenes: two-valued actions and balanced return words}

\subsection{Two-valued action on the directed edges of a fullerene}

A fullerene is the graph of a simple convex three-dimensional
polytope whose faces are pentagons and hexagons. Euler's
formula gives \(p_5=12\) and \(p_6=N/2-10\) for \(N\) vertices.
Following one turn repeatedly traverses a facial boundary;
the permutation \(R\) on directed edges therefore satisfies
\begin{equation}\label{faceturn}
 \det(I-tR)=(1-t^5)^{12}(1-t^6)^{N/2-10}.
\end{equation}
This separates the pentagonal defects from the ordinary
hexagonal faces. In graphene every facial cycle has length six.

Each turn cycle in a fullerene has length five or six,
so the right action of \(\mathcal M\) on \(D(F)\) satisfies
\[
 R^{30}=L^{30}=1,\quad
 \tr R^m=60\,\mathbf 1_{5\mid m}+(3N-60)\,\mathbf 1_{6\mid m}.
\]
It therefore factors through the ordinary triangle group
\(\mathcal G_{30}=\Delta(2,3,30)\) introduced above.
The corresponding two-valued group is the marked
orbit group \((Y_{30},a_{30})\), the same for every
fullerene. Its orbit map is \(p_{30}\); its involution
is \(\theta_{30}\). Only the action on the state space
\(D(F)\) depends on the particular fullerene.

\begin{theorem}\label{fullerene-action}
The group \(Y_{30}\) is cyclic (in the positive-power
sense) and noncommutative. Every fullerene \(F\) has the
two-valued right action
\begin{equation}\label{fullerene-act}
d\circ p_{30}(g)=[dg,d\theta_{30}(g)],
 \quad d\in D(F),\quad g\in \mathcal G_{30}.
\end{equation}
It yields a \(3N\)-dimensional representation of the
two-valued group algebra:
\begin{equation}\label{fullerene-rep}
 \widehat\rho_F:\mathbb C[Y_{30}]\longrightarrow
 \operatorname{End}(\mathbb C^{D(F)}),\qquad
 \widehat\rho_F(\mathbf e_{a_{30}})=H_F/2 .
\end{equation}
There are canonical surjective marked homomorphisms
\begin{equation}\label{all-quotients}
 (Y,a)\longrightarrow(Y_{30},a_{30})
             \longrightarrow(X,A)
\end{equation}
and the corresponding surjections of group algebras.
\end{theorem}
\begin{proof}
The two turns \(U,V\) generate \(\mathcal G_{30}\), since
\(UV^{-1}=r^2\) and \(s=r^{-1}U\). Since their orders divide thirty, their inverses are positive powers of the same generators.
Every group element is therefore the identity or a positive
word in the turns. Its orbit belongs to a power of
\(a_{30}\), by the two-valued law. The relation
\((rs)^6=1\) gives the equivariant quotient \(\mathcal G_{30}\to G\),
since \(6\mid30\); taking orbits gives \eqref{all-quotients}.
Noncommutativity follows from that of the quotient \(X\).
The action \eqref{fullerene-act} follows from
Proposition~\ref{coset-action}, and its linearization
\eqref{linearize} sends \(a_{30}\) to the unbiased
non-backtracking transition. This proves
\eqref{fullerene-rep}.
\end{proof}

In contrast to graphene, the action of \(Y_{30}\)
on a finite fullerene cannot be faithful, since
\(Y_{30}\) maps onto the infinite group \(X\).
It is an action on the \(3N\) directed edges themselves,
not on the set of all orientations of the graph,
and needs no edgewise reflection. It does not factor
through the marked quotient \(Y_{30}\to X\): the element
\(p_{30}(U^6)\) maps to the identity of \(X\), but acts
on a fullerene by \([R^6d,L^6d]\). For a directed edge on a pentagonal face,
one of these two values differs from \(d\).
The group-algebra representation consequently does not
factor through \(\mathbb C[X]\) either.

\subsection{Dependence on the initial directed edge and vertex}

The ordinary right action of \(\mathcal G_{30}\) on \(D(F)\)
is transitive, because reversal and the cyclic permutations
at vertices connect the directed edges of a connected graph.
For \(d\in D(F)\) let
\[
 K_d=\{g\in\mathcal G_{30}:dg=d\}
\]
be its stabilizer, an ordinary subgroup of index \(3N\).
With a fixed reference \(d_*\), the directed-edge set is
identified with the space of right cosets \(K_{d_*}\backslash
\mathcal G_{30}\) by \(K_{d_*}g\mapsto d_*g\).
For \(d=d_*g\) one has \(K_d=g^{-1}K_{d_*}g\).

\begin{proposition}\label{local-return}
Write \(\mathcal O_x=p_{30}^{-1}(x)\subset\mathcal G_{30}\)
for the ordinary orbit corresponding to \(x\in Y_{30}\).
For all \(m\geq0\),
\begin{equation}\label{rooted-stabilizer}
 n_m(F;d)=\sum_{x\in Y_{30}} \mult_x(P_m(a_{30}))\,
\frac{|\mathcal O_x\cap K_d|}{|\mathcal O_x|}.
\end{equation}
Equivalently, if \(\delta_d\) is the indicator function of
the state \(d\),
\begin{equation}\label{rooted-algebra}
 c_m(F;d)=
   \bigl(\widehat\rho_F(\mathbf e_{a_{30}}^m)\delta_d\bigr)(d).
\end{equation}
The count is unchanged by reversal,
\(n_m(F;Jd)=n_m(F;d)\), and is constant on directed-edge
orbits under graph automorphisms. In general it is
not constant over \(D(F)\).
\end{proposition}
\begin{proof}
The \(2^m\) words of length \(m\) in \(U,V\) represent
the \(2^m\) possible turn sequences from any given state,
including multiplicities if outcomes coincide.
A word with product \(g\) returns to \(d\) exactly
when \(g\in K_d\). The word distribution is invariant
under \(\theta_{30}\), which exchanges \(U,V\).
Its projection to orbit multisets is \(P_m(a_{30})\).
The distinct elements of each orbit therefore occur with equal multiplicity, giving \eqref{rooted-stabilizer}.
Equation \eqref{rooted-algebra} is
\eqref{rooted-edge} and \eqref{fullerene-rep}.
Invariance under reversal follows from
\(JH_F^mJ=(H_F^{\mathsf T})^m\).
A graph automorphism permutes the allowed directed-edge
transitions, hence preserves the diagonal counts.
The example of walks of length five below shows the dependence
on the starting point.
\end{proof}

The formula differs from \eqref{retH} for graphene,
where the ordinary group acts simply transitively
and the stabilizer is trivial. On a fullerene the
stabilizer depends on the root. Transitivity of
the ordinary group action does not itself imply
constancy of the return count: right multiplication
by a general group element need not commute with the
two turn operators.

For an initial vertex \(v\), put
\begin{equation}\label{rooted-vertex}
 n_m^{\rm cyc}(F;v)=\sum_{o(d)=v} n_m(F;d),
 \qquad
 c_m(F;v)=\tfrac13\sum_{o(d)=v}c_m(F;d)
         =\frac{n_m^{\rm cyc}(F;v)}{3\cdot2^m}.
\end{equation}
Here \(n_m^{\rm cyc}(F;v)\) is the number of cyclically
non-backtracking closed walks of length \(m\geq1\)
starting at \(v\), counting the choice of first edge.
The probability \(c_m(F;v)\) is the directed-edge
return probability averaged over the three initial
outgoing directed edges at \(v\). If the experiment
instead starts at \(v\) by choosing its first edge
uniformly and then makes \(m-1\) unbiased turns,
the probability of a cyclically non-backtracking
closed walk is \(n_m^{\rm cyc}(F;v)/(3\cdot2^{m-1})\).
The number of closed non-backtracking walks without
the cyclic condition (a return to \(v\) allowing the
last edge to be the reverse of the first) is
\[
 n_m^{\rm nb}(F;v)=
  \sum_{\substack{o(d)=v\\h(f)=v}}(H_F^{m-1})_{df}.
\]
To obtain \(n_m^{\rm cyc}(F;v)\) from this sum, keep only
\(f\ne Jd\). These distinctions specify the initial
state and the meaning of a closed path.

\begin{corollary}\label{five-local}
For an unoriented edge \(\epsilon\), let \(p_5(\epsilon)\)
be the number of its incident pentagonal faces, and for
a vertex \(v\) let \(p_5(v)\) be the number of pentagonal
faces incident with it. For either direction \(d\) of
\(\epsilon\) one has
\begin{equation}\label{five-root}
n_5(F;d)=p_5(\epsilon),\quad n_5^{\rm cyc}(F;v)=2p_5(v),\quad
c_5(F;v)=p_5(v)/48.
\end{equation}
Consequently \(c_5(F)=5/(4N)\) for every fullerene.
\end{corollary}
\begin{proof}
A fullerene is a simple 3-connected planar graph with
faces of length at least five. A chordless cycle of
length at most five must bound a face: if both discs
bounded by it contained vertices off the cycle,
3-connectivity would require at least three attachment
vertices on the cycle on each side. Cubicity permits
only one off-cycle edge at a boundary vertex, making
six distinct attachment vertices necessary. If a
disc contains no interior vertices, chordlessness
makes it a face. Applying this argument first to a
shortest cycle shows that the girth is five; hence
every five-cycle is itself chordless and facial.
A cyclically non-backtracking closed walk of length
five is necessarily a simple five-cycle, because a
repeated vertex would produce a shorter cycle.
For a fixed initial directed edge there is exactly
one such walk for each incident pentagon. If one incident
face is a pentagon and the other a hexagon, exactly one
of \(L^5,R^5\) returns; if both faces are pentagons, both
words return. The latter case cannot occur in a fullerene with isolated pentagons. Each
pentagon incident with \(v\) contributes two walks
starting at \(v\), with opposite directions around it.
Finally \(\sum_v p_5(v)=12\cdot5=60\), so averaging
\eqref{five-root} over all \(N\) vertices proves the
last equality.
\end{proof}

For example, if \(N>60\), there is a vertex incident
with no pentagon and a vertex incident with a pentagon.
Their counts in \eqref{five-root} differ. Thus for every fullerene with \(N>60\) the length-five
return count depends on the initial vertex.
The length-five count also detects pentagonal defects
directly on the edges, taking the values \(0,1,2\).

\subsection{Pentagon adjacency and separation}\label{pentagon-arrangement}

The classical pentagon adjacency indices and pentagon
separation are important characteristics of fullerene
isomers \cite{SWA-15,GM-15}. The following results express
such geometric data in terms of our representation.
Let \(q(d)=n_5(F;d)\), and let \(D_5\) denote the
diagonal matrix with entries \(q(d)\). In particular,
\[
 D_5=\operatorname{diag}(H_F^5)
    =32\operatorname{diag}
           (\widehat\rho_F(\mathbf e_{a_{30}}^5)),
\]
where \(\operatorname{diag}\) keeps only the diagonal
entries in the distinguished directed-edge basis.

\begin{proposition}\label{pentagon-index}
Let \(E_{55}(F)\) be the number of edges common to two
pentagons (the pentagon adjacency index). Then
\begin{equation}\label{pentagon-index-formula}
E_{55}(F)=\tfrac14\tr(D_5^2-D_5)=\tfrac14\tr D_5^2-30.
\end{equation}
In particular the isolated pentagon rule holds if and
only if \(D_5^2=D_5\).
\end{proposition}
\begin{proof}
By Corollary~\ref{five-local}, \(q(d)\) takes values in \(\{0,1,2\}\).
It equals two precisely when the underlying edge is shared by two
pentagons. The two orientations of each such edge together contribute
four to \(\sum_d q(d)(q(d)-1)\). Each of the twelve
pentagons contributes ten to \(\sum_d q(d)=120\).
\end{proof}
The trace \(\tr H_F^5=120\) is the same for every fullerene.
It is the distribution of its diagonal entries, not
the trace alone, that detects adjacent pentagons.
For example, the number of unoriented edges of type
pentagon--hexagon is \(60-2E_{55}(F)\), and the number
of type hexagon--hexagon is \(3N/2-60+E_{55}(F)\).

To recover the relative positions of the pentagons we use
the representation in the directed-edge basis together with
the twelve boundary vectors defined below. These matrix
elements refer to specified vectors and hence depend on more
than the abstract equivalence class of the representation.
List the pentagonal faces as \(P_1,\ldots,P_{12}\).
Let \(b_i\in\mathbb C^{D(F)}\) be the indicator
of the ten directed edges bounding \(P_i\) (both
directions of its five edges), and let \(B\) be the
matrix with columns \(b_i\). The pentagons themselves
are precisely the length-five orbits of the facial
turn permutation \(R\); adjoining the reversed edges
gives the indicated vectors. Define
\begin{equation}\label{pentagon-correlation}
C_m=B^{\mathsf T}H_F^m B=2^m B^{\mathsf T}
\widehat\rho_F(\mathbf e_{a_{30}}^m)B,\quad m\geq0.
\end{equation}
Thus \((C_m)_{ij}\) counts non-backtracking transitions
of length \(m\) from the directed boundary of \(P_i\)
to the directed boundary of \(P_j\). The count includes
the choice of both initial and terminal directed edges.

\begin{theorem}\label{pentagon-metric}
All matrices \(C_m\) are symmetric and have nonnegative
integer entries. For \(i\ne j\), \((C_0)_{ij}=2\) if
the two pentagons share an edge and is zero otherwise.
Write \(\delta_{ij}\) for the minimum graph distance
between a vertex on \(P_i\) and a vertex on \(P_j\).
If the pentagons are adjacent, \(\delta_{ij}=0\).
For nonadjacent pentagons,
\begin{equation}\label{pentagon-distance}
\delta_{ij}=\min\{m\geq1:(C_m)_{ij}>0\}-1.
\end{equation}
\end{theorem}
\begin{proof}
The columns of \(B\) are invariant under reversal \(J\).
The identity \(JH_F^mJ=(H_F^{\mathsf T})^m\)
therefore gives symmetry. The statement about \(C_0\)
follows from intersection of the two directed boundaries:
distinct faces of a convex polytope share at most one edge.
Nonadjacent faces cannot share a vertex in a simple
three-dimensional polytope, since each pair of faces
incident with one vertex also shares an edge.

Suppose \(P_i,P_j\) are distinct and nonadjacent.
If \((C_m)_{ij}>0\), then \(m\geq1\) and a directed-edge sequence
\(d_0,\ldots,d_m\) begins on \(P_i\) and ends on
\(P_j\). The intervening \(m-1\) edges join
\(h(d_0)\in P_i\) to \(o(d_m)\in P_j\), so
\(\delta_{ij}\leq m-1\).
Conversely, take a shortest path of length \(\delta_{ij}\)
between the two vertex sets. It has no internal vertex in
either set and its initial and terminal edges are not
boundary edges of the respective pentagons. Precede it
by an incoming boundary edge of \(P_i\) and follow it
by an outgoing boundary edge of \(P_j\). The resulting
path is non-backtracking and makes \(\delta_{ij}+1\)
turn transitions between the two directed boundaries.
This proves \eqref{pentagon-distance}.
\end{proof}

An analogous formula gives the classical face-distance \cite{GM-15}, which is measured in the
dual graph (rather than between primal vertices).
It uses the ordinary turn operators underlying our
two-valued representation. Put
\[
 \Pi=\frac1{30}\sum_{k=0}^{29}R^k,
 \qquad T=\Pi J\Pi.
\]
Here \(\Pi\) is the orthogonal projection onto functions
constant on each facial \(R\)-orbit. For a face \(f\)
of length \(s_f\in\{5,6\}\), let \(u_f\) be the
indicator of that orbit divided by \(\sqrt{s_f}\).
The vectors \(u_f\) form an orthonormal basis of
\(\operatorname{im}\Pi\). Since \(J\) exchanges the two
directed edges on the opposite sides of an edge, we have
\[
 \langle u_f,Tu_g\rangle=
 \begin{cases}
 0,& f=g,\\[2pt]
 \displaystyle\frac{\#\{\text{edges common to }f,g\}}{\sqrt{s_fs_g}},
    & f\ne g.
 \end{cases}
\]
Indeed, each edge separates two distinct faces, so reversal
never maps a directed edge into its own facial orbit.
Thus \(T\) in this basis is a positively weighted
adjacency matrix of the dual graph. In particular its
powers give the exact pentagon face-distances:
\[
 \operatorname{dist}_{F^*}(P_i,P_j)
   =\min\{k\geq0:\langle u_{P_i},T^k u_{P_j}\rangle>0\}.
\]
This expression uses the natural ordinary permutation
action lifting the two-valued action. It is independent
of reversing the orientation of the surface, which
exchanges the two turn permutations and conjugates the
facial orbit construction by \(J\).

Finally, the matrices \(C_m\) provide a test for the
two groups of six pentagons of a long capped nanotube.
Suppose the pentagons of each cap have pairwise
vertex-set distances at most an integer \(b\geq0\), and the distances
between pentagons in different caps are greater than
\(b\). By \eqref{pentagon-distance}, the graph on the
twelve pentagons joining distinct \(i,j\) whenever
\[
 \sum_{m=0}^{b+1}(C_m)_{ij}>0
\]
has precisely two connected components, each of six
vertices. The bounds hold for two fixed caps connected
by a sufficiently long hexagonal cylinder: the within-cap
distances are bounded inside the caps, whereas the
between-cap distances tend to infinity. This recovers
the cap partition from the matrices \(C_m\) once the twelve
boundary vectors have been specified,
without first assigning the pentagons to caps. We make no claim that the existence of two such clusters characterizes nanotubes.
The geometric criterion below uses balanced simple cycles.

\subsection{The normalized character and averaged return counts}

In the terminology of the Introduction, the normalized character
of a fullerene \(F\) is the normalized trace of the representation
\eqref{fullerene-rep}. Writing \(\chi_F(x)=\chi_F(\mathbf e_x)\)
for \(x\in Y_{30}\), we obtain
\[
 \chi_F(p_{30}(g))=\frac{1}{3N}\tr\rho_F(p_{30}(g))
 =\frac{\#\operatorname{Fix}(g)+
         \#\operatorname{Fix}(\theta_{30}(g))}{6N},
\]
where the fixed directed edges refer to the ordinary
right action on \(D(F)\).
By \eqref{algebra-power}, with powers now taken in
\(Y_{30}\), its averaged return probability is
\begin{equation}\label{fullerene-character}
c_m(F)=\frac{1}{3N}\tr \widehat\rho_F(\mathbf e_{a_{30}}^m)
 =2^{-m}\!\sum_{x\in Y_{30}} \mult_x(P_m(a_{30}))\,\chi_F(x).
\end{equation}
Thus the entire return sequence and, by \eqref{zeta},
the Ihara zeta function are determined by the character
on the powers of the marked element. This is the
representation-theoretic counterpart of \eqref{retH}
and \eqref{zetan} for graphene.

\subsection{Zigzags and the character of the two-valued action}
\label{zigzags}

The zigzag structure of fullerenes has been extensively
studied in \cite{DFS-03,DDF-04,DD-05,DDS-13}; see also
\cite[Section 2.12]{BE-17}. On a trivalent ribbon graph,
a zigzag is a non-backtracking path whose successive
turns alternate between \(R\) and \(L\). Equivalently,
every consecutive pair of edges lies on a face and
no consecutive triple follows a single facial boundary.
A periodic zigzag is considered up to cyclic shifts
and reversal, with primitivity meaning that it is not
a repetition of a shorter periodic zigzag. Its length
is even, since the alternation is cyclic. A zigzag
need not be a simple cycle. Denote by \(z_{2m}(F)\)
the number of primitive zigzags of length \(2m\).
The list of lengths with these multiplicities is
the length part of the classical zigzag vector
(the refined vectors also record intersections).

There are distinguished elements in the two-valued group
\(Y_{30}\):
\begin{equation}\label{zigzag-elements}
 x_m^{\rm zz}=p_{30}((UV)^m)=p_{30}((VU)^m),
 \qquad m\geq1.
\end{equation}
The equality follows from the involution
\(\theta_{30}(U)=V\), \(\theta_{30}(V)=U\).
In the representation of the group algebra we have
\begin{equation}\label{zigzag-operator}
 \widehat\rho_F(\mathbf e_{x_m^{\rm zz}})
     =\tfrac12\big((RL)^m+(LR)^m\big).
\end{equation}
Here and below \(dR=Rd\) and \(dL=Ld\) denote individual turns.
In a right action, \(dRL\) means first turning right and then
left. This agrees with the product of pullbacks on functions.
The two permutations \(RL\) and \(LR\) are conjugate.
Hence, writing \(P=RL\) (chronological turn order),
\begin{equation}\label{zigzag-trace}
 3N\chi_F(x_m^{\rm zz})=\tr(P^m)
    =\#\operatorname{Fix}(P^m).
\end{equation}
We emphasize that \(\mathbf e_{x_m^{\rm zz}}\) is not
defined as the \(m\)-th power of \(\mathbf e_{x_1^{\rm zz}}\).
Such powers admit independent choices of the two blocks
at successive stages, whereas a zigzag alternates globally.

\begin{theorem}\label{zigzag-character}
For every fullerene \(F\) of order \(N\) and every \(m\geq1\),
the zigzag length multiplicities satisfy
\begin{equation}\label{zigzag-inversion}
z_{2m}(F)=\frac{3N}{2m}\sum_{d\mid m} \mu(m/d)\,\chi_F(x_d^{\rm zz}),
\end{equation}
where \(\mu\) is the arithmetic M\"obius function.
Equivalently,
\begin{align}
 3N\chi_F(x_m^{\rm zz})&=\sum_{d\mid m}2d\,z_{2d}(F),
       \label{zigzag-divisor}\\
 \det(I-t^2RL)&=\prod_{m\geq1}(1-t^{2m})^{2z_{2m}(F)}.
       \label{zigzag-det}
\end{align}
In particular \(\sum_{m\geq1}2m\,z_{2m}(F)=3N\).
The normalized character alone determines \(N\) and all zigzag
lengths with their multiplicities.
\end{theorem}
\begin{proof}
By \eqref{fullerene-character} and Corollary~\ref{five-local},
the linear extension of the character gives
\[
 \chi_F(\mathbf e_{a_{30}}^5)=c_5(F)=\frac{5}{4N},
\]
which determines \(N\).
To retain the alternating phase, consider the permutation
\(\mathsf T\) of \(D(F)\times\{R,L\}\) defined by
\[
 \mathsf T(d,\varepsilon)=(d\varepsilon,\bar\varepsilon),
 \qquad \bar R=L,\quad\bar L=R.
\]
The phase specifies the next turn. Every orbit of
\(\mathsf T\) has even length, and its intersection
with the phase \(R\) is exactly one orbit of \(P\),
since \(\mathsf T^2(d,R)=(dRL,R)\).
Thus oriented primitive zigzags of length \(2m\)
are in bijection with cycles of \(P\) of length \(m\).

Reversal of an oriented zigzag is implemented on
the augmented states by
\(\mathsf J(d,\varepsilon)=(Jd,\varepsilon)\).
The identities \(JRJ=L^{-1}\) and \(JLJ=R^{-1}\) give
\(\mathsf J\mathsf T\mathsf J=\mathsf T^{-1}\).
No orbit of \(\mathsf T\) can be carried to itself by
\(\mathsf J\): if \(\mathsf J x=\mathsf T^k x\),
preservation of the phase forces \(k\) to be even,
and \(\mathsf T^{k/2}x\) would then be a fixed point of
\(\mathsf J\). This is impossible because the directed
edge reversal \(J\) has no fixed points.
Reversal therefore pairs distinct oriented zigzags.
There are exactly \(2z_{2m}(F)\) cycles of \(P\)
of length \(m\).

Each such cycle contributes \(m\) fixed points to
\(P^j\) if \(m\mid j\), and no fixed points otherwise.
Together with \eqref{zigzag-trace} this proves
\eqref{zigzag-divisor}, and arithmetic M\"obius inversion
gives \eqref{zigzag-inversion}. The cycle decomposition
gives \eqref{zigzag-det} and, by counting the states
of \(P\), the stated sum of lengths.
\end{proof}

The permutation description of zigzags and M\"obius inversion for cycle lengths are classical.
The point of \eqref{zigzag-inversion} is their realization
by character evaluations in a single two-valued group
for all fullerenes, which also makes the graphene quotient
and the character limit applicable to zigzags.

For the dodecahedral fullerene \(C_{20}\), the six
zigzags have length ten. For the truncated icosahedral
fullerene \(C_{60}\), the ten zigzags have length eighteen.
Both examples satisfy \(\sum_m2m z_{2m}=3N\).

\paragraph{Graphene and its cylindrical quotients.}
In the affine coordinates \eqref{affine}, the word
\((LR)^m\) has product \((ma_1,1)\), and
\((RL)^m\) has product \((ma_2,1)\).
These are nonzero translations for every \(m\geq1\).
Hence there are no periodic zigzags in the planar lattice.
On the infinite cylindrical quotient \(\HH_\tau\),
a zigzag with initial lift \((z,u)\) closes after
\(2m\) turns precisely if
\[
   mu a_1\in\Z\tau\quad\text{or}\quad mu a_2\in\Z\tau,
\]
for its respective initial turn. This follows from
the same winding condition as in Proposition~\ref{tube}.
In the convention \(\tau=p a_1+q a_2\), \(p\geq q\geq0\)
and \(p+q>0\), periodic zigzags occur exactly when
\(q=0\): the six possible headings give the directions
of the six shortest nonzero lattice translations,
and \(\tau\) is parallel to one of these directions
exactly in that case. Their primitive period is then
\(2p\). Thus periodic zigzags distinguish zigzag nanotubes from the other cylindrical quotients.

\subsection{Balanced simple cycles and curvature}

\begin{theorem}\label{balance}
Let \(C\) be a simple cycle in a fullerene, oriented so that
the disk patch \(D\) lies on its left. Write \(\ell(C),r(C)\)
for its left and right turn counts, and \(p(D)\) for the
number of pentagons in \(D\). Then
\begin{equation}\label{curv}
 \ell(C)-r(C)=6-p(D).
\end{equation}
In particular the cyclic word of \(C\) is balanced if and
only if the two parts contain six pentagons each.
\end{theorem}
\begin{proof}
At a boundary vertex of \(D\), the patch degree is two at
a left turn and three at a right turn. This identifies the
turn word with the vertex boundary code of \cite[Section 2.6]{BE-17}.
For \(I\) interior vertices, \(E\) edges and \(p,h\) pentagonal
and hexagonal faces, the identities are
\[
 2E=3I+2\ell+3r,\quad
 5p+6h=2E-\ell-r,\quad
 I+\ell+r-E+p+h=1.
\]
Eliminating \(I,E,h\) gives \eqref{curv}; this is the
turn-word form of \cite[Proposition 2.6.1]{BE-17}.
The complementary patch has \(12-p\) pentagons.
\end{proof}

\begin{corollary}\label{zigzag-balance}
Every simple zigzag of a fullerene separates its twelve
pentagons into two sets of six.
\end{corollary}
\begin{proof}
Its turn word contains equally many \(R\)'s and \(L\)'s,
so Theorem~\ref{balance} applies.
\end{proof}
For a simple zigzag of length \(2m\), the boundary codes
of the two adjacent disk patches each consist of \(m\)
entries equal to two, by \cite[Lemma 2.12.1]{BE-17},
and the zigzag borders an \(m\)-belt along each side
by \cite[Lemma 2.12.2]{BE-17}.
This brings the alternating-word subfamily into the
geometry of six-pentagon cap separation. Self-intersecting
zigzags do not give such a disk decomposition.

The same proof in a patch of a trivalent cellulation of an
oriented surface with disjoint simple boundary cycles gives
the discrete Gauss--Bonnet formula
\[
 \ell-r+\sum_{f\subset D}(6-\deg f)=6\chi(D).
\]
For a simple cycle in graphene bounding a disk we have
\(\ell-r=6\) in its positive orientation, so no such planar
cycle is balanced. On a fullerene, on the other hand, there
always exists a balanced simple cycle: a shelling of the
faces has an initial disk containing exactly six pentagons
(cf.~\cite[Theorem 3.2.5]{BE-17}).
Thus the existence of a balanced simple cycle alone does not characterize
nanotubes. The length of the cycle is essential.

\subsection{Characterizing bounded-circumference nanotubes}

Let \(\FF_N\) denote the set of combinatorial isomorphism
classes of fullerenes with \(N\) vertices.
We use the precise definition of a capped \((p,q)\)-nanotube
in \cite[Definition 2.7.2, Construction 2.7.1, Proposition
2.7.1]{BE-17}. Its cylindrical part contains a belt of
\(p+q\) hexagons of the specified turn type, or equivalently
a standard segment of the infinite \((p,q)\)-nanotube
closed by two six-pentagon caps. Define, for an integer \(k\geq0\),
\[
 \TT_{N,\leq k}=
 \{F\in\FF_N: F\ \text{is a capped }(p,q)\text{-nanotube for }
                    p+q\leq k\}.
\]
Here the bound \(k\) is fixed; a fullerene may admit more
than one cylindrical description. Let
\[
 b(F)=\min\{|C|:C\text{ is a balanced simple cycle in }F\}.
\]
The preceding shelling argument shows that \(b(F)\) is
finite for every fullerene.

We use the finite families \(\mathcal Q_j\) of simple disk partitions
defined inductively in \cite[Construction 3.2.1]{BE-17}. All faces
have at most six sides. The curvature of a partition is the sum
of \(6-s\) over its faces, where \(s\) is the number of sides of
each face. Each member of \(\mathcal Q_j\) has curvature six and
\(j\) boundary vertices of degree three. Among partitions with
these data, two further conditions characterize \(\mathcal Q_j\).
The boundary faces do not form a belt of hexagons, and the partition
contains no subpartition in \(\mathcal Q_i\) for \(i<j\).

The necessity of these conditions follows from the construction
and \cite[Lemma 3.2.1]{BE-17}. Conversely, by
\cite[Theorem 3.2.2(2)]{BE-17}, such a partition \(D\) is obtained
by adding zero or more \(j\)-belts of hexagons to a partition \(D_1\)
that either belongs to \(\mathcal Q_j\) or contains a member of
\(\mathcal Q_i\) for some \(i<j\). The first condition rules out
the addition of any belt, so \(D=D_1\). The second excludes the
latter alternative. Hence \(D\in\mathcal Q_j\).

We write \(\mathcal Q_j^{\{5,6\}}\) for the members of
\(\mathcal Q_j\) having only pentagonal and hexagonal faces.
For the patches called \(C_i\) and \(C_{2,i}\) in
\cite[Section 2.12]{BE-17} we use \(\mathcal C_i\) and
\(\mathcal C_{2,i}\), to distinguish them from the matrices \(C_m\).
The patch \(\mathcal C_1\) consists of a pentagon surrounded by
five pentagons. Let \(\mathcal D_{5s}\) be the fullerene obtained
by joining two copies of \(\mathcal C_1\) with \(s\geq0\) intervening
5-belts of hexagons \cite[Construction 2.12.1]{BE-17}.
Thus \(\mathcal D_0\) is the dodecahedron and the remaining
members of this family are the \((5,0)\)-nanotubes.

Related classifications were obtained using cyclic edge cuts.
Kardo\v{s} and \v{S}krekovski \cite[Theorems 2 and 4, Corollary 5]{KS08}
classified fullerenes with nontrivial cyclic 5-edge cuts and those
with nondegenerate cyclic 6-edge cuts, and described the corresponding
caps. For the case of five edges see also Kutnar and Maru\v{s}i\v{c}
\cite{KM08}. Here we use characteristic patches to describe the
same tube types in terms of the minimum length of a balanced
simple cycle, including the initial members of the families.

The lower bound on \(b(F)\) below also follows from the cyclic 5-edge-connectivity
of fullerenes \cite{Doslic}. The characteristic patches give the
equality case as well.

\begin{proposition}\label{min-balanced}
Every fullerene satisfies \(b(F)\geq10\), and
\[
 b(F)=10\quad\Longleftrightarrow\quad
 F\cong\mathcal D_{5s}\quad\text{for some }s\geq0.
\]
Every balanced simple cycle of length ten is a simple zigzag.
In particular, \(b(F)\geq12\) outside this family and
\(\TT_{N,\leq k}=\varnothing\) for \(k\leq4\).
\end{proposition}
\begin{proof}
Let \(C\) be a balanced simple cycle of length \(2j\).
The girth is five, so \(j\geq3\). On either side of \(C\)
the faces form a simple disk partition, since the polytope is
simple and two distinct faces intersect, if at all, in a common
face of lower dimension. By Theorem~\ref{balance}, each disk
contains six pentagons and has \(j\) boundary vertices of each
of the degrees two and three.

By \cite[Theorem 3.2.2(2) and Remark 3.2.4]{BE-17}, each disk
either contains a member of \(\mathcal Q_i^{\{5,6\}}\) for some
\(i<j\), or is obtained from a member of \(\mathcal Q_j^{\{5,6\}}\)
by adding zero or more \(j\)-belts of hexagons. Now
\cite[Corollary 3.2.2(1)--(2)]{BE-17} gives
\[
 \mathcal Q_i^{\{5,6\}}=\varnothing\quad(2\leq i<5),
 \qquad \mathcal Q_5^{\{5,6\}}=\{\mathcal C_1\}.
\]
Thus \(j\geq5\). If \(j=5\), the two disks are obtained from
\(\mathcal C_1\) by adding \(s_1\) and \(s_2\) such belts.
Each addition preserves the boundary code \((2,2,2,2,2)\).
Hence the turns alternate by \cite[Lemma 2.12.1]{BE-17}, and
gluing gives \(\mathcal D_{5s}\) with \(s=s_1+s_2\).
Conversely, the boundary of the initial \(\mathcal C_1\) in
every \(\mathcal D_{5s}\) is a balanced simple cycle of length ten.
Finally, a standard belt in a capped \((p,q)\)-nanotube has a
balanced boundary of length \(2(p+q)\) (see the proof of
Theorem~\ref{char}), so \(p+q\geq5\).
\end{proof}

\begin{theorem}\label{char}
For each fixed \(k\geq3\) the following statements hold.
\begin{enumerate}
\item For every sufficiently large feasible \(N\),
\begin{equation}\label{character}
F\in\TT_{N,\leq k}\quad\Longleftrightarrow\quad b(F)\leq2k,\qquad F\in\FF_N.
\end{equation}
\item There is a constant \(C_k\), independent of \(N\), such that
\begin{equation}\label{count}
 \#\{F\in\FF_N:b(F)\leq2k\}\leq C_k .
\end{equation}
In particular the same bound holds for \(|\TT_{N,\leq k}|\)
for every \(N\).
\end{enumerate}
\end{theorem}
\begin{proof}
For \(k=3,4\), both assertions follow immediately from
Proposition~\ref{min-balanced}. Suppose henceforth that \(k\geq5\).

For \(j\geq3\), denote by \(\BB_j\) the family in
\cite[Construction 3.2.2]{BE-17}. Start with \(Q\in\mathcal Q_j\),
add \(h\geq0\) successive \(j\)-belts of hexagons when possible,
and attach \(Q'\in\mathcal Q_j\) along the final boundary.
For a fullerene both partitions consist of six pentagons and
some number of hexagons. Put
\(\BB_{\leq k}=\bigcup_{2\leq j\leq k}\BB_j\), where the special
family \(\BB_2\) contains no fullerenes.

By \cite[Theorem 3.2.3]{BE-17}, if a simple three-dimensional
polytope with faces of size at most six contains a disk patch
of curvature six with \(j\) boundary vertices of degree three,
then the polytope belongs to \(\BB_{\leq j}\).
Conversely, each construction in \(\BB_j\) includes such a patch:
one of its two initial partitions. By
\eqref{curv} that patch has \(j\) degree-two vertices as
well and its boundary is a balanced cycle of length \(2j\).

Applying \eqref{curv} to a shortest balanced cycle, and
using the converse just described, gives the following equivalence for every order,
\begin{equation}\label{Bfamily}
 b(F)\leq2k\quad\Longleftrightarrow\quad
 F\in\BB_{\leq k},\qquad F\in\FF_N.
\end{equation}
By \cite[Proposition 3.2.1]{BE-17}, all but finitely many
polyhedra in each fixed \(\BB_j\) are generalized
\((p,q)\)-nanotubes with \(p+q=j\). For members of the
fullerene class these are the capped nanotubes of
\cite[Definition 2.7.2]{BE-17}. The union of the exceptions for \(j\leq k\)
is finite, so for sufficiently large \(N\) the right-hand
side of \eqref{Bfamily} implies membership in \(\TT_{N,\leq k}\).

Conversely, in a \((p,q)\)-nanotube let \(j=p+q\).
The standard \(j\)-belt has two simple boundaries;
each cap has six pentagons by \cite[Construction 2.7.1]{BE-17}.
The \(j\) edges between successive hexagons of the belt have
one endpoint on each boundary. In each complementary cap
these endpoints are exactly the \(j\) degree-two vertices.
By \eqref{curv} there are also \(j\) degree-three vertices,
so each boundary is a balanced cycle of length \(2j\).
This proves the converse for every \(N\) and proves
\eqref{character}.

To count these fullerenes, restrict \(\mathcal Q_j\) to partitions having
only pentagonal and hexagonal faces, and denote its finite
cardinality by \(q_j\). Write \(f(Q)\) for the number of faces
in such a partition. For each fixed pair \(Q,Q'\) in the
construction, the number \(h\) of intervening hexagon belts
is determined by the order \(N\):
\begin{equation}\label{vertexcount}
 \frac N2+2=f(Q)+f(Q')+hj.
\end{equation}
If the resulting value of \(h\) is not a nonnegative integer, the chosen
pair cannot yield a fullerene of order \(N\). To see why an intermediate belt contributes no further
gluing factor, list the degree-two boundary vertices in cyclic
order. Each receives one new edge. If the boundary arc between
two successive vertices has length \(l\), the hexagon attached
along it already uses \(l+2\) edges, so its outer path must
have length \(4-l\). Thus each admissible belt is determined
up to isomorphism relative to the old boundary
\cite[Construction 3.1.3 and Lemma 3.1.1]{BE-17}. Any final
identification of the two boundary cycles of length \(2j\)
has at most \(4j\) possibilities (cyclic shifts and reversal).
The restriction to valid gluings can only decrease this
number. Thus \(\BB_j\cap\FF_N\) has at most \(4j q_j^2\)
members, independently of \(N\). By Proposition~\ref{min-balanced} and
\eqref{Bfamily}, only indices \(j\geq5\) contribute. Summing
over \(5\leq j\leq k\) proves \eqref{count}.
\end{proof}

In particular, for fixed \(k\geq3\), a sufficiently large
fullerene containing a simple zigzag of length at most
\(2k\) belongs to \(\TT_{N,\leq k}\), by
Corollary~\ref{zigzag-balance} and Theorem~\ref{char}.
A zigzag lying in a cap need not determine the chirality of the nanotube; the cylindrical period calculation in
Section~\ref{zigzags} concerns a zigzag in the infinite
hexagonal region itself.

\noindent\textit{Comparison with Liu--Xiang--Zou.}
Their Lemma~3.8 \cite{LXZ-26} bounds the number of
fullerenes of a fixed order \(N\) in a prescribed finite
set of tube types by a constant times \(N\).
Theorem~\ref{char} improves this to a constant
independent of \(N\), by fixing the two characteristic
patches and using the exact order rather than an upper
bound on the size of the intervening segment. The
characterization also applies to every sufficiently
large fullerene containing a short balanced simple
cycle, without imposing a distance condition from the
pentagons.

\begin{remark}
For a balanced patch with \(j\geq3\) right turns, its edge
boundary code \(\alpha\) consists of the \(j\) positive
distances between consecutive right turns, cyclically.
The nanotubular codes of \cite[Definition 3.1.1]{BE-17}
are precisely those with entries in \(\{1,2,3\}\) and with
the ones and threes alternating after all twos have been deleted
(the all-two code is allowed). By \cite[Lemma 3.1.3]{BE-17},
such a code, and only such a code, allows an arbitrary
number of successive \(j\)-belts of hexagons to be added.
This is the local extension test in the finite construction.
For every fixed \(N,k\), one can enumerate the bounded family
\eqref{Bfamily} using the two characteristic caps and
\eqref{vertexcount}, and test the finite candidates for the
belt condition in \cite[Definition 2.7.2]{BE-17}. For sufficiently large
\(N\) the balanced-word criterion alone suffices.
No uniform assertion as the circumference bound \(k\)
grows with \(N\) is made here.
\end{remark}

The criterion can be implemented with the turn operators
without knowing a cap decomposition in advance. For each initial directed edge, enumerate all words of lengths \(2j\),
\(j\leq k\), containing \(j\) letters \(L\) and \(j\) letters
\(R\); retain only those that return to the initial directed edge and visit
distinct vertices before closing the cycle.
The number of such tests is at most
\(3N\sum_{j=1}^k\binom{2j}{j}\) and each has bounded cost for
fixed \(k\). The existence of a retained word is exactly
\(b(F)\leq2k\). Simplicity cannot be omitted: a balanced
closed word with self-intersections need not separate the
pentagons into two sets of six.

\pagebreak[3]
\begin{lemma}\label{short-zz}
Every primitive zigzag of length at most twenty in a fullerene
is simple.
\end{lemma}
\begin{proof}
Write the vertices of the zigzag as \(v_i\), with indices taken
modulo its length \(n\). Suppose a vertex occurs twice in one
period. Among all pairs of equal vertices choose a pair of least
positive cyclic separation \(m\). Thus \(m\leq n/2\leq10\).
The intervening walk is a simple cycle \(C\) by minimality and
the absence of immediate reversals. In particular \(m\geq5\).

Suppose first that \(m\leq9\). The \(m-1\) internal turns of this
walk alternate. Only the turn closing \(C\) may break the
alternation. Orient \(C\) so that its turn counts satisfy
\(r\leq\ell\). Then \(r\leq4\), \(\ell\leq5\) and \(r\geq1\).
For the disk on the left, let \(I\) be the number of interior
vertices and \(h\) the number of hexagons. The identities in the
proof of Theorem~\ref{balance} give
\[
 I=10-2\ell+r+2h\geq r.
\]
At most \(r\) edges join interior vertices to the boundary, since
only the right turns have degree three in this disk. If there
are \(s\) such edges, the subgraph induced by the interior vertices
has \((3I-s)/2\geq I\) edges and hence contains a cycle.
Take a connected component containing a cycle. Its edges to \(C\)
form a cut of size at most four. The other side is connected,
since every remaining component off \(C\) attaches to \(C\),
and contains \(C\) itself. This contradicts cyclic 5-edge-connectivity
\cite{Doslic}.

It remains to consider \(m=10\), so \(n=20\). Renumber the walk
so that \(v_0=v_{10}\). At each visit the walk uses two of the
three incident edges, so the visits share an edge. If they traverse
it in opposite directions, then \(v_1=v_9\) or \(v_{19}=v_{11}\),
contrary to minimality. Otherwise the same directed edge occurs
ten steps apart. Since ten is even, the next turn is also the
same at both occurrences. A directed edge and the next turn
determine the entire alternating walk. Thus the walk repeats
after ten steps, contrary to primitivity.
\end{proof}

\begin{corollary}[Character criterion]\label{ten-character}
For the element \(x_5^{\rm zz}=p_{30}((UV)^5)\) of
\eqref{zigzag-elements},
\[
 \chi_F(x_5^{\rm zz})>0
 \quad\Longleftrightarrow\quad b(F)=10
 \quad\Longleftrightarrow\quad
 F\cong\mathcal D_{5s}\ \text{for some }s\geq0 .
\]
\end{corollary}
\begin{proof}
As \(z_2(F)=0\), \eqref{zigzag-divisor} gives
\(3N\chi_F(x_5^{\rm zz})=10z_{10}(F)\).
By Lemma~\ref{short-zz} every primitive zigzag of length ten is
simple and hence balanced. Conversely, Proposition~\ref{min-balanced}
shows that every balanced simple cycle of length ten is a zigzag.
This proves both equivalences.
\end{proof}

Let \(\mathfrak F_1,\ldots,\mathfrak F_5\) be the families of
\cite[Constructions 2.12.1--2.12.5]{BE-17}, including their initial
members. In particular, \(\mathfrak F_1=\{\mathcal D_{5s}:s\geq0\}\).
Apart from finitely many initial exceptions, the five families
consist of nanotubes of types
\[
 (5,0),\quad (6,0),\quad (5,1),\quad (4,2),\quad (3,3),
\]
respectively.

\begin{proposition}\label{twelve-balanced}
For every fullerene,
\[
 b(F)\leq12\quad\Longleftrightarrow\quad
 F\in\bigcup_{i=1}^5\mathfrak F_i .
\]
In particular, \(b(F)=12\) precisely on
\(\bigl(\bigcup_{i=2}^5\mathfrak F_i\bigr)\setminus\mathfrak F_1\).
\end{proposition}
\begin{proof}
Proposition~\ref{min-balanced} settles the case \(b(F)=10\).
If \(b(F)=12\), either disk bounded by a shortest balanced
simple cycle has curvature six and six boundary vertices of
degree three. By \cite[Theorem 3.2.2(2) and Corollary 3.2.2]{BE-17},
it contains \(\mathcal C_1\) or one of
\[
 \mathcal C_{2,1},\ldots,\mathcal C_{2,5},
 \quad\mathcal C_3,\quad\mathcal C_4,\quad\mathcal C_5 .
\]
The assertion in \cite[Corollary 3.2.2(3)]{BE-17} is that every
member of \(\mathcal Q_6^{\{5,6\}}\) \emph{contains} one of the
eight displayed patches. The list need not exhaust
\(\mathcal Q_6^{\{5,6\}}\). These patches characterize the
corresponding families by
\cite[Proposition 2.12.2 and Theorems 2.12.2--2.12.5]{BE-17}.
Conversely, each family member contains a corresponding patch.
The boundary of \(\mathcal C_1\) has length ten, and each patch
in the display contains six pentagons and has six boundary
vertices of degree three. Its boundary is therefore balanced
and has length twelve by Theorem~\ref{balance}.
\end{proof}

\begin{proposition}[Isolated pentagons]\label{ipr-balanced}
If \(F\) satisfies the isolated pentagon rule (IPR), then
\(b(F)\geq18\). Equality holds exactly for the buckminsterfullerene
\(C_{60}\) and its \((9,0)\)-IPR nanotube extensions in
\cite[Construction 3.3.1]{BE-17}.
\end{proposition}
\begin{proof}
Every subpatch of an IPR-fullerene has no adjacent pentagons.
Among the characteristic patches subject to this restriction,
\cite[Lemma 3.3.2]{BE-17} gives
\[
 \mathcal Q_i^{\rm IPR}=\varnothing\quad(i<9),\qquad
 \mathcal Q_9^{\rm IPR}=\{I_1\}.
\]
Applying the decomposition in the proof of
Proposition~\ref{min-balanced} to a balanced simple cycle of
length \(2j\) gives \(j\geq9\). If \(j=9\), both disks are
obtained from \(I_1\) by adding 9-belts of hexagons, possibly
none. By \cite[Theorem 3.3.2]{BE-17}, the presence of \(I_1\)
characterizes the stated family among IPR-fullerenes.
Conversely, the boundary of \(I_1\) is balanced and has length
eighteen, since the patch has six pentagons and nine boundary
vertices of degree three.
\end{proof}

\begin{corollary}[Character criterion for IPR-fullerenes]\label{ipr-character}
For every IPR-fullerene \(F\),
\[
 \chi_F(x_9^{\rm zz})>0\quad\Longleftrightarrow\quad b(F)=18.
\]
Thus this character value is positive precisely for \(C_{60}\)
and its \((9,0)\)-IPR extensions in \cite[Construction 3.3.1]{BE-17}.
\end{corollary}
\begin{proof}
There are no zigzags of length two. A primitive zigzag of length
six would be simple by Lemma~\ref{short-zz} and balanced, in
contradiction to Proposition~\ref{min-balanced}. Hence
\eqref{zigzag-divisor} with \(m=9\) gives
\[
 3N\chi_F(x_9^{\rm zz})=18z_{18}(F).
\]
If this is positive, Lemma~\ref{short-zz} gives a simple zigzag
of length eighteen. Its turn word is balanced, so
Proposition~\ref{ipr-balanced} implies \(b(F)=18\).

Conversely, if \(b(F)=18\), then \(F\) contains \(I_1\).
We verify that its boundary is a zigzag. In the construction of
\(I_1\) in \cite[Fig.~22 and proof of Lemma 3.3.2]{BE-17},
the central hexagon is surrounded alternately by three pentagons
and three hexagons. These expose paths of two and three edges,
respectively. Between consecutive degree-two vertices of this
inner patch there are therefore three boundary arcs of length
one and six of length two. Each two-edge arc meets a pentagon,
so the face attached along it in the next belt must be a hexagon
by the IPR. The three remaining faces must be pentagons, since
\(I_1\) contains six pentagons in all. Each new face shares two
edges with its neighbours in the belt and exposes
\(6-2-2=2\) or \(5-1-2=2\) boundary edges. Thus the boundary
code of \(I_1\) consists of nine twos. Its boundary is a simple
zigzag of length eighteen by \cite[Lemma 2.12.1]{BE-17}.
\end{proof}

\subsection{A new proof of local weak convergence to graphene}
\label{local-proof}

For a fullerene \(F\), let \(P(F)\) denote the set of its
vertices incident with pentagonal faces and let
\(Z_r(F)\) be the number of vertices whose rooted induced
radius-\(r\) ball is not isomorphic to a graphene ball.
We use the intrinsic metric \(d_S\) on the sphere \(S\) obtained
by gluing regular unit-side pentagons and hexagons. The cone points
are precisely the vertices of \(P(F)\), and each has angle less
than \(2\pi\).

\begin{lemma}\label{metric-bound}
For graph vertices \(u,w\) and integers \(d\geq0\),
\[
 d_F(u,w)\leq2d_S(u,w),\qquad |B_F(u,d)|\leq\pi(d+1)^2.
\]
\end{lemma}
\begin{proof}
Put \(f(x)=d_F(u,x)\) on the vertices. Assign to the centre of
each face the mean of the maximum and minimum boundary values,
and extend \(f\) affinely on the triangles joining the centre
to the edges. The tangential component of the gradient along
a base edge has absolute value at most one. The oscillation on
the boundary is at most two for a pentagon and three for a hexagon.
Thus the centre value differs from the midpoint value by at most
one and \(3/2\), respectively. Dividing by the corresponding
apothem bounds the absolute normal component by
\(\max\{2\tan(\pi/5),\sqrt3\}=\sqrt3\).
Hence the gradient has norm at most two on each triangle.
The continuous extension is therefore \(2\)-Lipschitz in the
intrinsic length metric, proving the first inequality.

A metric ball of radius \(a\) has area at most \(\pi a^2\).
Indeed, a minimizing geodesic cannot pass through a cone point
in its interior, since the two angles on its sides would both
have to be at least \(\pi\). From a centre of total angle
\(\alpha\leq2\pi\), follow each ray in the tangent cone up to
its first cone point or distance \(a\), whichever comes first.
Away from the origin and the endpoints this map is locally
isometric by flatness. Its image covers the regular points of
the open ball apart from the centre, by existence of minimizing
geodesics on the compact surface. Its area is thus at most
\(\alpha a^2/2\), even with overlaps. The closed ball estimate
follows by decreasing the radius to \(a\) from above.

Join the centre of each face to its edge midpoints. Each resulting
vertex region in an \(n\)-gon has area \(\frac14\cot(\pi/n)\)
and lies within distance one of its vertex by convexity and the
circumradius bound. The three regions at each vertex have total
area at least \(\frac34\cot(\pi/5)>1\). For vertices in \(B_F(u,d)\)
their interiors are disjoint and they lie in the intrinsic ball
of radius \(d+1\) about \(u\). Comparing areas proves the claim.
\end{proof}

\begin{proposition}[Local reconstruction]\label{flat-limit}
For an integer \(r\geq2\), set \(d_r=10(r+1)\).
Suppose that \(d_F(v,P(F))>d_r\).
Then the rooted induced ball \(B_F(v,r)\) is either a graphene
ball or a ball in \(\HH_\tau\) with
\(\tau=pa_1+qa_2\), \(p\geq q\geq0\) and \(5\leq k=p+q\leq r\).
The identifications preserve the cyclic orders up to simultaneous
reversal. In the second case \(k\) is the first radius at which
the ball differs from graphene, and
\[
 \delta=|B_{\HH}(o,k)|-|B_F(v,k)|,\qquad
 p=k-\delta+1,\qquad q=\delta-1.
\]
The shortest balanced simple cycles through \(v\) then have
length \(2k\). There are exactly \(\binom{k}{p}\) of them
without orientation, all in \(B_F(v,k)\). In particular
\(b(F)\leq2r\).
\end{proposition}
\begin{proof}
\emph{Local development.}
Set \(L=r+1\), \(R=4L\). Lemma~\ref{metric-bound} gives
\(d_S(v,P(F))>5L\). Identify the tangent plane at \(v\)
with the oriented Euclidean plane, aligning the star at the
origin \(o\) of the honeycomb with that at \(v\).
The exponential map \(\Phi:D_R\to S\) on the open disk of
radius \(R\) is defined everywhere on this disk. Radial
geodesics can be continued since they stay at distance greater
than \(L\) from the cone points. Developing a chain of flat charts
along each ray identifies nearby rays with straight segments,
so \(\Phi\) is an orientation-preserving local isometry.
It need not be injective. Its image misses all pentagonal faces,
each of whose points is within two units of a cone point.
Induction along edges using the angles \(2\pi/3\) shows that
\(\Phi\) maps the full stars of vertices in \(B_{\HH}(o,L)\)
onto the corresponding stars of \(F\). These stars lie in
\(D_R\) since \(L+1<R\). Hence paths of length at most \(L\)
from \(v\) lift from \(o\).

\emph{Identifications.}
If \(x,y\in B_{\HH}(o,L)\) have the same image, let \(g\)
be the direct Euclidean isometry taking \(x\) to \(y\) with
linear part \((d\Phi_y)^{-1}d\Phi_x\). Then
\(\Phi\circ g=\Phi\) on \(D_R\cap g^{-1}D_R\).
Indeed this intersection is convex, and equality of the values
and differentials is an open and closed condition there by
local uniqueness of Euclidean isometries. Since \(g\) matches
two honeycomb stars, it preserves the honeycomb. Its rotation
angle is a multiple of \(\pi/3\). For a nontrivial rotation
of angle \(\theta\) about \(c\),
\[
 |c-x|=\frac{|x-y|}{2|\sin(\theta/2)|}\leq2L,\qquad
 |c|\leq3L<R.
\]
Thus \(c\) belongs to the intersection. Differentiation at \(c\)
would give \(dg=I\), a contradiction. Hence \(g\) is translation
by a lattice vector of length at most \(2L\).

\emph{Local periods.}
Call \(t\in\Lambda\) with \(|t|\leq2L\) a period if
\(\Phi(z+t)=\Phi(z)\) whenever both arguments lie in \(D_R\).
Two independent periods \(t,u\) would give a fundamental
parallelogram
\[
 \{at+bu: |a|,|b|\leq1/2\}\subset\overline D_{2L}\subset D_R .
\]
The maps on opposite sides agree on neighbourhoods under
translation, including at the corners by composition.
Thus \(\Phi\) would descend to a local isometry from the compact
flat torus \(\mathbb R^2/(\Z t+\Z u)\) into \(S\setminus P(F)\).
Its image would be open and closed in \(S\), yet would miss the
cone points. This contradicts connectedness.

All periods are therefore collinear. If nonzero periods exist,
choose a shortest one \(\tau\), using discreteness of \(\Lambda\).
For periods \(t,u\) in the same direction with \(|t|\geq|u|\),
the identity \(\Phi(z+t-u)=\Phi(z+t)=\Phi(z)\) holds near zero.
It extends to the whole overlap for \(t-u\) by local uniqueness,
so \(t-u\) is a period. Repeated subtraction shows that all
periods are multiples of \(\tau\). Consequently, for
\(x,y\in B_{\HH}(o,L)\),
\[
 \Phi(x)=\Phi(y)\quad\Longleftrightarrow\quad y-x\in\Z\tau ,
\]
where we take \(\tau=0\) if necessary. For the reverse implication
all intermediate translates lie on the segment from \(x\) to \(y\).

\emph{Induced balls.}
Path lifting now gives the same vertex fibres over the radius-\(r\)
balls of \(F\) and of the quotient. Lift an edge from a representative
in \(B_{\HH}(o,r)\). Its other endpoint lies in \(B_{\HH}(o,r+1)\),
where the same equivalence determines whether it represents a
vertex of the smaller ball in either graph. This proves equality
of induced adjacencies. The full stars match, so turns are preserved
even at boundary vertices. Translations preserve the sublattices,
excluding loops. Distinct neighbours of the root have distinct
images in \(F\), excluding parallel edges there and hence everywhere
by vertex transitivity of the quotient.

For a nonzero period normalize its direction by a honeycomb
symmetry, allowing simultaneous reversal of cyclic orders.
By Proposition~\ref{first-radius}, the ball differs from graphene
exactly when \(k=p+q\leq r\), and then \(\delta=q+1\).
A contractible simple cycle on the flat cylinder has total turn
\(\pm2\pi\). An essential one has total turn zero by Gauss--Bonnet
on the annulus between it and a distant parallel closed geodesic.
Since each turn is \(\pm\pi/3\), the essential simple cycles
are precisely the balanced ones. Every cycle through the root
of length at most \(2k\) lies in the radius-\(k\) ball, so
Proposition~\ref{first-radius} gives the stated minimum and count
in \(F\). Proposition~\ref{min-balanced} implies \(k\geq5\),
and Theorem~\ref{balance} gives six pentagons on each side.
In a graphene ball no balanced simple cycle through the root
of length at most \(2r\) is possible.
\end{proof}

\begin{corollary}\label{small-radii}
For \(r\geq2\) and \(b(F)>2r\),
\[
 Z_r(F)\leq C(r):=60\pi(10r+11)^2 .
\]
This holds for every fullerene for \(2\leq r\leq4\) and for
every IPR-fullerene for \(2\leq r\leq8\).
\end{corollary}
\begin{proof}
By Proposition~\ref{flat-limit} the exceptional vertices lie in
the union of at most sixty balls of radius \(d_r\) about vertices
of \(P(F)\). Apply Lemma~\ref{metric-bound} and Propositions
\ref{min-balanced} and~\ref{ipr-balanced}.
\end{proof}

\begin{corollary}\label{geometry-stronger}
Fix an integer \(r\geq2\). For all sufficiently large feasible \(N\),
if a fullerene \(F\in\FF_N\) has any non-hexagonal
radius-\(r\) ball centred at distance greater than
\(d_r\) from \(P(F)\), then \(F\) is a capped
\((p,q)\)-nanotube with \(p+q\leq r\).

For \(F_N\) uniform on the unlabelled isomorphism
classes \(\FF_N\), and each fixed \(k\geq3\),
\begin{equation}\label{rare}
 \PP(F_N\in\TT_{N,\leq k})=O_k(N^{-9}).
\end{equation}
For \(k=3,4\) the probability in \eqref{rare} is zero by
Proposition~\ref{min-balanced}. For \(r\geq2\) put
\(E_{N,r}=\{F\in\FF_N:b(F)\leq2r\}\).
There are nondecreasing finite constants \(D_r\), with
\(D_2=D_3=D_4=0\), such that \(|E_{N,r}|\leq D_r\) for all \(N\).
For all sufficiently large feasible \(N\), with threshold and
\(c>0\) independent of \(r\),
\begin{equation}\label{exception-prob}
 \PP(F_N\in E_{N,r})\leq c^{-1}D_rN^{-9}.
\end{equation}
Hence for each fixed \(r\geq2\),
\begin{equation}\label{geometry-tail}
 \PP\bigl(Z_r(F_N)>C(r)\bigr)=O_r(N^{-9}).
\end{equation}
\end{corollary}
\begin{proof}
For \(r\leq4\) the proof of Corollary~\ref{small-radii} excludes
such a ball. For \(r\geq5\), Proposition~\ref{flat-limit} gives
\(b(F)\leq2r\), and Theorem~\ref{char} applies with \(k=r\).
To estimate the denominator, we use the known enumeration bound
\[
 |\FF_N|\geq cN^9
\]
for sufficiently large feasible \(N\), as in
\cite[Remark 4]{BBCKS-25} and \cite[\S2, (2.2)--(2.3)]{LXZ-26},
or directly from
\cite[Theorem 3.26]{ES-25}. Indeed the leading term of the
oriented count at order \(2n\) is a positive constant
times \(\sigma_9(n)=\sum_{d\mid n}d^9\), with lower-order
terms \(O(n^{8+\epsilon})\) for every \(\epsilon>0\).
Each unoriented fullerene has at most two oriented spherical
map classes, by uniqueness of the spherical embedding of a
3-connected planar graph. Since \(\sigma_9(n)\geq n^9\),
the lower bound follows. Together with \eqref{count}
this proves \eqref{rare}.
Take \(D_r=\sup_N |E_{N,r}|\), finite by \eqref{count}
for \(r\geq5\) and zero for \(2\leq r\leq4\) by
Proposition~\ref{min-balanced}. The enumeration bound gives
\eqref{exception-prob}, and Corollary~\ref{small-radii}
gives \eqref{geometry-tail}.
\end{proof}

\begin{theorem}[New proof of Conjecture 1 of \cite{BBCKS-25}]
\label{new-proof}
Let \(F_N\) be uniform on \(\FF_N\) and, conditionally
on \(F_N\), let \(o_N\) be a uniform vertex.
For every fixed integer \(r\geq0\),
\[
\PP\bigl(B_{F_N}(o_N,r)\not\cong B_{\HH}(o,r)\bigr)=O_r(N^{-1}).
\]
For each fixed \(r\geq2\) the order is sharp. More precisely,
\[
 \frac{20}{N}\leq
 \PP\bigl(B_{F_N}(o_N,r)\not\cong B_{\HH}(o,r)\bigr)
 \leq\frac{C(r)}{N}+O_r(N^{-9}),
\]
with zero remainder for \(2\leq r\leq4\). In particular uniform
random fullerenes converge locally weakly to graphene.
\end{theorem}
\begin{proof}
For \(r\geq2\) condition on \(F_N\). By Corollary~\ref{small-radii}
and \eqref{exception-prob}, the discrepancy probability satisfies
\[
 \frac{\E Z_r(F_N)}N\leq\frac{C(r)}N+\PP(F_N\in E_{N,r}).
\]
For smaller radii, use the estimate for \(r=2\).
For the lower bound, the twelve pentagons have sixty vertex--face
incidences, and each vertex accounts for at most three. At least
twenty vertices therefore have a five-cycle in their radius-two
ball. Since graphene is bipartite, the discrepancy probability is
at least \(20/N\) for \(r\geq2\), as in \cite[Section 4]{LXZ-26}.
\end{proof}

The proof combines the local development in
Proposition~\ref{flat-limit}, the turn-word characterization
and the characteristic-patch count of Theorem~\ref{char},
and the enumeration bound \cite{ES-25}. The improvement from
\(O_r(N^{-8})\) in \cite[Section 4]{LXZ-26} to \(O_r(N^{-9})\)
in \eqref{rare} concerns the probability of the exceptional
tube families. The order for a uniform root remains \(N^{-1}\).

\begin{remark}
Under any coupling of the \(F_N\), almost surely, for every
fixed \(r\geq2\) and all sufficiently large feasible \(N\),
\[
 \frac{20}{N}\leq\frac{Z_r(F_N)}{N}\leq\frac{C(r)}{N}.
\]
Indeed \eqref{geometry-tail} is summable for each \(r\), so
the first Borel--Cantelli lemma applies simultaneously over
the countably many radii. The middle term is the total variation
distance between the empirical distribution of rooted radius-\(r\)
balls in \(F_N\) and the point mass at \(B_{\HH}(o,r)\).
This almost sure statement concerns the distribution over
vertices of each sampled graph. It does not assert eventual
agreement for a sequence of independently sampled roots.
\end{remark}

In particular, for a fixed \(m\geq1\), take
\(r=\max\{2,m+1\}\). Off the exceptional family in
Corollary~\ref{geometry-stronger} the rooted count
\(n_m(F;d)\) equals its planar graphene value for every
directed edge whose origin has a graphene radius-\(r\)
ball. Indeed \eqref{rooted-edge} is determined by that
ball and is invariant under interchanging left and right turns.
Only a bounded number of origins near pentagons can
violate this equality.
Unless otherwise stated, radii and tube bounds are fixed as
\(N\) tends to infinity.

\subsection{Convergence of characters and asymptotic factorization}

Let \(q:Y_{30}\to X\) be the marked group homomorphism
in \eqref{all-quotients} and \(q_*:\mathbb C[Y_{30}]
\to\mathbb C[X]\) its group-algebra homomorphism.
Write
\[
 \tau_X\!\left(\sum_{x\in X} b_x\mathbf e_x\right)=b_e
\]
for the coefficient of the identity. This is a trace:
under the embedding \eqref{invariant-alg} it is the
usual identity-coefficient trace on \(\mathbb C[G]\).
Recall from Section~6.4 that the normalized character of \(F\)
satisfies \(\chi_F(B)=(3N)^{-1}\tr\widehat\rho_F(B)\)
for \(B\in\mathbb C[Y_{30}]\).

Let \(\ell(x)\) be the minimum length of a positive word in
\(U,V\) representing an element of \(p_{30}^{-1}(x)\), with
the empty word allowed. This is finite by Theorem~\ref{fullerene-action}
and independent of the representative since \(\theta_{30}\)
exchanges the generators. For \(B=\sum_x b_x\mathbf e_x\) put
\[
 K_x=60\pi(10\ell(x)+21)^2,\qquad
 K_B=\sum_x|b_x|K_x,\qquad \|B\|_1=\sum_x|b_x|.
\]

\begin{theorem}\label{character-limit}
For \(m\geq1\), if \(b(F)>2(m+1)\), then simultaneously for
all \(B\) supported on \(\ell(x)\leq m\),
\begin{equation}\label{uniform-character}
 |\chi_F(B)-\tau_X(q_*B)|\leq K_B/N .
\end{equation}
For each fixed \(B\in\mathbb C[Y_{30}]\),
\begin{equation}\label{character-prob}
 \PP\bigl(|\chi_{F_N}(B)-\tau_X(q_*B)|>K_B/N\bigr)=O_B(N^{-9}),
\end{equation}
and \(\E|\chi_{F_N}(B)-\tau_X(q_*B)|\leq K_B/N+O_B(N^{-9})\).
\end{theorem}
\begin{proof}
For \(s=\ell(x)\geq1\) put \(r=s+1\). A path of \(s\) turns,
including the initial edge, lies in the radius-\(r\) ball of
its origin. At distance greater than \(10(r+1)\) from \(P(F)\),
Proposition~\ref{flat-limit} identifies this ball with graphene
when \(b(F)>2r\). Reversing all cyclic orders interchanges the
two words in the orbit, counted with multiplicity. By regularity
of the ordinary graphene action, the averaged fixed-point
indicator is \(\mathbf1_{\{q(x)=e\}}=\tau_X(q_*\mathbf e_x)\).
At most \(C(r)=K_x\) origins lie within the distance threshold
by Lemma~\ref{metric-bound}. At each of their three outgoing
edges the error is at most one. Averaging gives \(K_x/N\).
The identity has zero error. Summation proves
\eqref{uniform-character}. On the exceptional family the error
is at most \(\|B\|_1\), since both functionals take values in
\([0,1]\) on the basis. Apply \eqref{exception-prob} with
\(r=m+1\) for a fixed support bound \(m\).
\end{proof}

\paragraph{The kernel of the quotient map.}
Write \(I=\ker(q_*:\mathbb C[Y_{30}]\to\mathbb C[X])\).
On this ideal no lower bound on \(b(F)\) is needed.

\begin{lemma}\label{local-words}
Let \(m\geq0\) and \(d_F(v,P(F))>2(m+1)\). Fix an outgoing
edge at \(v\) and a reference directed edge in graphene.
For turn words of length at most \(m\), the terminal directed
edge in \(F\) is a function of the terminal directed edge in
graphene, with the indicated initial edges.
\end{lemma}
\begin{proof}
By Lemma~\ref{metric-bound} choose \(m+1<R<d_S(v,P(F))\).
As in Proposition~\ref{flat-limit}, the exponential map on
\(D_R\) is a local isometry. Align the initial edges preserving
orientation. All segments of the graphene paths lie in the
closed disk of radius \(m+1\). Starting with the initial edge,
each subsequent segment maps to the prescribed edge since
each visited vertex is regular and its three angles are
\(2\pi/3\). The map is single-valued on the disk, even when
distinct points have the same image. Thus equal terminal
edges have equal images.
\end{proof}

\begin{proposition}\label{rank-bound}
For \(0\ne B\in I\) put \(M=\max_{b_x\ne0}\ell(x)\).
For every fullerene of order \(N\),
\[
 \operatorname{rank}\widehat\rho_F(B)\leq180\pi(2M+3)^2,\qquad
 |\chi_F(B)|\leq\frac{60\pi(2M+3)^2}{N}\|B\|_1 .
\]
\end{proposition}
\begin{proof}
At each edge with origin as in Lemma~\ref{local-words} for
\(m=M\), the row of \(\widehat\rho_F(\mathbf e_x)\) depends
only on \(q(x)\) for \(x\) in the support. Indeed the two
graphene endpoints, with multiplicities, are determined by
that orbit and the lemma maps them to the endpoints in \(F\).
Since \(\sum_{q(x)=z}b_x=0\) for every \(z\), the row of the
sum vanishes. By Lemma~\ref{metric-bound} at most
\(3\cdot60\pi(2M+3)^2\) rows remain. Each diagonal entry has
absolute value at most \(\|B\|_1\), proving both bounds.
\end{proof}

\paragraph{Weighted completion.}
Let \(A_2\) consist of all series with
\[
 \|B\|_{1,2}=\sum_x |b_x|(1+\ell(x))^2<\infty .
\]
This weighted \(\ell^1\) space is a unital Banach algebra.
Each orbit in a product of \(x,y\) has length at most
\(\ell(x)+\ell(y)\), and the normalized coefficients are
nonnegative with sum one. Submultiplicativity follows from
\(1+s+t\leq(1+s)(1+t)\). The quotient map extends continuously
to \(q_*:A_2\to\ell^1(X)\) with normalized orbit convolution.
The basis operators are averages of unitary permutations, so
\(\|\widehat\rho_F(B)\|_{\rm op}\leq\|B\|_1\). In particular
the representations and both trace functionals extend continuously.

\begin{corollary}\label{simultaneous}
Put \(C_0=60\pi\cdot21^2\). For every fullerene,
\begin{equation}\label{dual-bound}
 \|\chi_F-\tau_X\circ q_*\|_{A_2^*}
 \leq\max\left\{\frac{C_0}{N},\frac4{b(F)^2}\right\}.
\end{equation}
Under any coupling of the uniform \(F_N\), on one event of
probability one, \(b(F_N)\to\infty\) and the characters converge
in \(A_2^*\) to \(\tau_X\circ q_*\). On this event
\eqref{uniform-character} holds eventually for every fixed
\(B\in\mathbb C[Y_{30}]\). Moreover there are deterministic
integers \(r_N\to\infty\) such that eventually, simultaneously
for all \(B\) supported on \(\ell(x)\leq r_N-1\),
\[
 |\chi_{F_N}(B)-\tau_X(q_*B)|\leq C_0\|B\|_{1,2}/N .
\]
\end{corollary}
\begin{proof}
For \(s=\ell(x)\) with \(s+1<b(F)/2\), the basis error divided
by \((1+s)^2\) is at most \(K_x/(N(1+s)^2)\leq C_0/N\),
including the identity. Otherwise it is at most
\((1+s)^{-2}\leq4/b(F)^2\). Summation gives \eqref{dual-bound}.
Apply Borel--Cantelli to \eqref{exception-prob} for each fixed
integer radius and intersect the countably many resulting events.
For the last assertion take
\[
 r_N=\max\{2\leq r\leq\lfloor N^{1/4}\rfloor:D_r\leq N^7\}
\]
for large \(N\), and set \(r_N=2\) otherwise. Every fixed radius
is eventually admissible. By \eqref{exception-prob} the failure
probabilities for \(b(F_N)>2r_N\) are \(O(N^{-2})\).
Another application of Borel--Cantelli and
\eqref{uniform-character} proves the assertion. No particular
power law for \(r_N\) follows without bounds on \(D_r\).
\end{proof}

\begin{proposition}[Trace norm on the completed ideal]\label{trace-ideal}
Let \(I_2=\ker(q_*:A_2\to\ell^1(X))\). For every \(B\in I_2\)
and every fullerene,
\[
 \|\widehat\rho_F(B)\|_{S_1}\leq3240\pi\|B\|_{1,2},\qquad
 |\chi_F(B)|\leq\frac{540\pi}{N}\|B\|_{1,2},
\]
where \(\|T\|_{S_1}\) is the sum of the singular values of \(T\).
\end{proposition}
\begin{proof}
Choose a shortest representative \(s(z)\in q^{-1}(z)\) for
each \(z\in X\). Since \(\ell(s(q(x)))\leq\ell(x)\), the expansion
\[
 B=\sum_x b_x(\mathbf e_x-\mathbf e_{s(q(x))})
\]
converges absolutely in \(A_2\) by cancellation on each fibre.
For \(t=\ell(x)\) the operator of each difference has rank at most
\(180\pi(2t+3)^2\) by Proposition~\ref{rank-bound} and operator
norm at most two. Use
\(\|T\|_{S_1}\leq\operatorname{rank}(T)\|T\|_{\rm op}\)
and \(2t+3\leq3(1+t)\), then sum. For the second bound each
diagonal difference has absolute value at most one, since both
entries are in \([0,1]\). The same row count divided by \(3N\)
and summation give the sharper scalar estimate.
\end{proof}

\paragraph{Asymptotic factorization.}
For any sequence \(F_j\) of orders \(N_j\to\infty\), put
\[
 \mathfrak M=\prod_j\operatorname{End}(\mathbb C^{D(F_j)}),\qquad
 \mathfrak J=\{(T_j)\in\mathfrak M:
       \operatorname{rank}(T_j)/(3N_j)\to0\}.
\]
The rank inequalities for sums and products make \(\mathfrak J\)
a two-sided ideal. Proposition~\ref{rank-bound} shows that the
coordinatewise representation modulo \(\mathfrak J\) factors
through \(\mathbb C[X]\), even for tubes of bounded circumference.
Likewise, in the algebra of uniformly operator-norm bounded
sequences, those with \(\|T_j\|_{S_1}/(3N_j)\to0\) form an ideal
by the trace norm inequality for products. Modulo this ideal
the representation of \(A_2\) factors through \(A_2/I_2\)
by Proposition~\ref{trace-ideal}.

\begin{corollary}\label{exact-kernel}
If \(b(F_j)\to\infty\), the kernel on \(\mathbb C[Y_{30}]\)
modulo \(\mathfrak J\) is exactly \(I\). Thus
\(\mathbb C[X]\to\mathfrak M/\mathfrak J\) is injective.
In particular this holds almost surely for the uniform fullerenes
in increasing order under any coupling.
\end{corollary}
\begin{proof}
The group algebra involution restricts to
\(\mathbf e_x^*=\mathbf e_{x^{-1}}\) and commutes with \(q_*\).
The finite representations preserve it since the permutations
are unitary. Apply \eqref{dual-bound} to \(B^*B\). For \(B\ne0\),
bounding the sum of squared singular values by the rank times
\(\|B\|_1^2\) gives
\[
 \liminf_j\frac{\operatorname{rank}\widehat\rho_{F_j}(B)}{3N_j}
 \geq\frac{\tau_X((q_*B)^*(q_*B))}{\|B\|_1^2}.
\]
The numerator is the sum of squared absolute values of the
ordinary group coefficients of \(q_*B\) under
\eqref{invariant-alg}. It is positive whenever \(q_*B\ne0\).
The reverse inclusion follows from Proposition~\ref{rank-bound},
and Corollary~\ref{simultaneous} supplies a single event for all \(B\).
\end{proof}

\paragraph{Returns and zigzags.} We now apply Theorem~\ref{character-limit} to powers of the marked element and to alternating words.

\begin{corollary}\label{limit}
For each fixed \(m\geq0\), with \(P_m=P_m(A)\) in \(X\),
there exists a constant \(K_m\) such that
\[
\begin{aligned}
 \PP\left(\left|c_m(F_N)-2^{-m}\mult_e(P_m)\right|
                      > K_m/N\right)&=O_m(N^{-9}),\\
 \E\left|c_m(F_N)-2^{-m}\mult_e(P_m)\right|&=O_m(N^{-1}).
\end{aligned}
\]
\end{corollary}
\begin{proof}
Apply Theorem~\ref{character-limit} to
\(B=\mathbf e_{a_{30}}^m\).
Its normalized character is \(c_m(F_N)\) by
\eqref{fullerene-character}, while
\(\tau_X(q_*B)=2^{-m}\mult_e(P_m(A))\) by
\eqref{algebra-power}.
\end{proof}

\begin{corollary}\label{zigzag-bound}
For each fixed \(m\geq1\), there is a constant
\(C_m^{\rm zz}\), independent of \(N\), such that
\[
 \PP\big(z_{2m}(F_N)>C_m^{\rm zz}\big)=O_m(N^{-9}),
 \quad \E z_{2m}(F_N)=O_m(1).
\]
The bound holds simultaneously for any fixed finite set
of zigzag lengths, with constants depending on that set.
Moreover, for fixed \(k\geq3\), the probability of
having even one simple zigzag of length at most \(2k\)
is \(O_k(N^{-9})\). For \(k=3,4\) this last probability is zero
by Corollary~\ref{zigzag-balance} and Proposition~\ref{min-balanced}.
\end{corollary}
\begin{proof}
By the computation of alternating words in graphene
(Section~\ref{zigzags}), \(q(x_m^{\rm zz})\ne e\).
Consequently \(\tau_X(q_*\mathbf e_{x_m^{\rm zz}})=0\).
Theorem~\ref{character-limit} bounds
\(\chi_{F_N}(x_m^{\rm zz})\) by a constant times \(N^{-1}\)
outside an event of probability \(O_m(N^{-9})\).
All summands on the right of \eqref{zigzag-divisor}
are nonnegative, so
\[
 2m z_{2m}(F_N)\leq 3N\chi_{F_N}(x_m^{\rm zz}).
\]
The probability estimate follows, and taking expectations
and using Theorem~\ref{character-limit} proves the
expectation bound. For finitely many lengths, take the union of the exceptional events.
For the simple-zigzag assertion, use the implication
after Theorem~\ref{char} and the exceptional-family
estimate \eqref{rare}.
\end{proof}

For each fixed moment, Liu, Xiang and Zou
\cite[Corollary 1.2]{LXZ-26} obtain an \(O(N^{-1})\) bound
on the expected absolute error. We give a tail estimate at
this scale.
Let \(\mu_F\)
denote the empirical adjacency spectral measure of \(F\)
and fix a polynomial \(f\).
The diagonal of an adjacency power of degree \(j\)
is determined by a radius-\(j\) ball and has absolute
value at most \(3^j\). The same ball argument, with
\(r\geq\max\{2,\deg f\}\), therefore gives
\[
 \PP\left(\left|\int f\,d\mu_{F_N}
             -\int f\,d\mu_{\HH}\right|>K_f/N\right)
                    =O_f(N^{-9})
\]
for a constant \(K_f\) depending on the degree and coefficients
of \(f\). Under any coupling, \(\mu_{F_N}\) converges weakly to \(\mu_{\HH}\) almost surely. Indeed, apply
Borel--Cantelli to the monomials of all nonnegative integer
degrees. On the resulting event all moments converge, and all
measures are supported on \([-3,3]\), where polynomials are
uniformly dense in the continuous functions.

For return probabilities the \(N^{-1}\) rate in expectation
is sharp in general. Corollary~\ref{five-local} gives
\(c_5(F)=5/(4N)\) for every fullerene of order \(N\), whereas
\(c_5(\HH)=0\) by bipartiteness.

\subsection{Kekul\'e structures and the Hashimoto operator}\label{kekule}

A Kekul\'e structure of a fullerene \(F\) is a perfect matching
\(P\) of its graph \cite{BE-operations}. Austin et al.~\cite{Austin}
counted these structures for all \(1812\) isomers of \(C_{60}\).
Doubling every edge of \(P\) gives a four-valent multigraph
on \(N\) vertices. Contracting the matching gives a four-valent
graph on \(N/2\) vertices (see also \cite[\S9.4]{Erokhovets-19}).
The transition graph \(\mathsf{D}_F\) of Section~\ref{turn-reps}
has \(3N\) vertices and is independent of \(P\). We can describe
all the matchings on this one graph.

\begin{proposition}[Perfect matchings and the Hashimoto operator]\label{matching}
Let \(\Gamma\) be a simple cubic graph, finite or infinite, and put
\(Q_\Gamma=H_\Gamma/2\) on all functions on \(D(\Gamma)\).
Perfect matchings correspond bijectively to binary functions
\(f\colon D(\Gamma)\to\{0,1\}\) satisfying
\[
 (I+2Q_\Gamma)f=\mathbf 1 .
\]
Equivalently, they correspond to eigenfunctions
\(\varphi=3f-\mathbf 1\) of \(Q_\Gamma\) with eigenvalue
\(-1/2\) and values in \(\{-1,2\}\).
\end{proposition}
\begin{proof}
Mark both orientations of each matched edge by \(1\) and all
other states by \(0\). A marked state has no marked successor,
and an unmarked state has exactly one. This gives the equation.

Conversely, put \(S_v=\sum_{o(e)=v}f(e)\). For every edge \(e\)
directed out of \(v\), the equation at \(Je\) reads
\[
 f(Je)=1-S_v+f(e).
\]
If \(S_v=2\), taking the unique \(e\) with \(f(e)=0\) gives
\(f(Je)=-1\). If \(S_v=3\), every such \(e\) gives the same
contradiction. Thus \(S_v\leq1\). Adding the equations for
the two orientations of an edge \(uv\) gives \(S_u+S_v=2\).
Consequently every \(S_v=1\) and \(f(Je)=f(e)\), as required.
The eigenfunction formulation follows from
\(Q_\Gamma\mathbf 1=\mathbf 1\).
\end{proof}

For a fullerene \(Q_F=\widehat\rho_F(\mathbf e_{a_{30}})\).
The number of Kekul\'e structures is therefore
\[
 \#\left(\ker\bigl(Q_F+\tfrac12 I\bigr)
              \cap\{-1,2\}^{D(F)}\right).
\]
In each local hexagon the two marked states are opposite.
The formula uses the coordinates of the eigenspace in the
directed-edge basis. The multiplicity of the eigenvalue alone
does not specify this intersection.

A \emph{Fries structure} is a Kekul\'e structure that maximizes
the number of hexagons with three alternating matched edges.
This maximum is the \emph{Fries number} \(\operatorname{Fr}(F)\)
\cite{Salami-Ahmadi}. We express it in the same eigenspace and
recover the classical upper bound \cite{SWA-15}.

\begin{corollary}[Spectral characterization of the Fries number]\label{fries}
Let \(F\) be a fullerene on \(N\) vertices. Put
\[
 S_F=\ker(I+2Q_F)\cap\{-1,2\}^{D(F)},\qquad
 L_p(\varphi)=\sum_{d\in\partial p}\varphi(d),
\]
where the boundary of each face \(p\) is traversed in either
of its two orientations. Then
\[
 \operatorname{Fr}(F)=
 \max_{\varphi\in S_F}
 \#\{p:|\partial p|=6,\ L_p(\varphi)=3\}
 \ \leq\ \frac{N}{3}.
\]
\end{corollary}
\begin{proof}
By Proposition~\ref{matching}, \(\varphi=3f-\mathbf 1\) for the
indicator of the two orientations of a perfect matching. Hence
\(L_p\) is independent of the chosen orientation. If \(k\) edges
of \(p\) are matched, then \(L_p(\varphi)=3k-|\partial p|\).
For a hexagon this equals \(3\) precisely when \(k=3\), in which
case the matched edges alternate. This proves the formula.
Each of the \(N/2\) matched edges belongs to two faces, so the
total number of incidences of matched edges with faces is \(N\).
Each hexagon counted in the maximum uses three such incidences.
\end{proof}

\paragraph{Example: the icosahedral \(C_{60}\).}
The edges shared by two hexagons form a perfect matching, since
each vertex belongs to one pentagon and two hexagons. This is
the Fries structure described in \cite{Austin}. Its function
\(\varphi\) has \(L_p(\varphi)=-5\) on every pentagon and
\(L_p(\varphi)=3\) on every hexagon. Thus
\(\operatorname{Fr}(C_{60})=20\). Equality in the incidence
bound leaves no matched edge on a pentagon.

In fact, \(\varphi\) is the unique \emph{real} solution of
\((I+2Q_F)\varphi=0\) with value \(-1\) on the pentagon boundaries.
To see this, set \(t_v=\sum_{o(d)=v}\varphi(d)\).
For \(d=(u,v)\) the equation reads
\(\varphi(d)-\varphi(Jd)+t_v=0\). Adding the equation for \(Jd\)
gives \(t_u+t_v=0\). An odd cycle forces these sums to vanish
on the cycle, and connectedness gives \(t_v=0\) everywhere.
Thus \(\varphi(d)=\varphi(Jd)\). At each vertex the two pentagon
edges have value \(-1\), forcing the third value to be \(2\).

\section{Conclusion}

At the centre of this paper is the representation theory of cyclic
noncommutative two-valued groups and its applications to graphene,
nanotubes and fullerenes. The Conway tree provides a common geometric
model. Chekhov's projective turn correspondence and the normalized
Hashimoto operator represent the same marked element in two different
representations. For an infinite nanotube, the return probabilities
averaged over the three initial directions determine the normalized
parameters \((p,q)\). For a fullerene, the normalized character
determines the mean return probabilities and the zigzag length
distribution. It also detects equality in the bounds \(b(F)\geq 10\)
for all fullerenes and \(b(F)\geq 18\) for fullerenes with isolated
pentagons.

The rank estimates and the convergence of characters depend on
different aspects of the geometry. Far from the pentagons, a
neighbourhood admits a flat development even when it wraps around
a narrow tube. This suffices to bound the rank of the operator
associated with each fixed \(B\in\ker q_*\cap\mathbb C[Y_{30}]\)
independently of the fullerene. To obtain convergence of characters
we must also control short cylindrical periods. Counting the
corresponding patches gives this control for uniform random
fullerenes. Under any coupling, the normalized characters converge
almost surely to \(\tau_X\circ q_*\) in the norm of \(A_2^*\).

These results suggest several questions. Which other geometric
invariants of a fullerene can be recovered from its normalized
character? Does the character determine the fullerene up to
isomorphism, and if not, what additional data are needed?
Can the number of Kekul\'e structures be recovered from the
normalized character alone, without the directed-edge basis
used in Proposition~\ref{matching}?
For other families of trivalent ribbon graphs, how do the facial
relations affect the associated two-valued groups and their
representations? Finally, quantitative bounds on the number of
characteristic patches as the boundary length increases could
give an explicit growth rate for the word-length threshold \(r_N\)
in Corollary~\ref{simultaneous}.

\noindent
Steklov Mathematical Institute of the Russian Academy of Sciences, Moscow, Russia;\\
Steklov International Mathematical Center, Moscow, Russia;\\
Centre of Integrable Systems, P.\,G.~Demidov Yaroslavl State University, Yaroslavl, Russia.\\
buchstab@mi-ras.ru

\end{document}